\documentclass{article}

\usepackage[utf8]{inputenc}
\usepackage[T1]{fontenc}
\usepackage[english]{babel}
\usepackage{mathpazo} 
\usepackage{sansmath} 

\usepackage[left=2.3cm, right=2.3cm, top=3cm, bottom=3cm]{geometry}
\usepackage[small, sc]{titlesec}
\usepackage{placeins}
\usepackage{environ}
\usepackage{verbatimbox}
\usepackage{longtable}
\usepackage{caption}
\usepackage{subcaption}
\usepackage[active]{srcltx} 

\usepackage{amsmath}
\usepackage{amssymb}
\usepackage{amsthm}      
\usepackage{mathtools}
\usepackage{empheq}
\usepackage{bigints}
\usepackage{mathrsfs}
\usepackage{cancel}
\usepackage{bm}          
\usepackage{xfrac}

\usepackage{graphicx}
\usepackage{xcolor}
\usepackage{colorspace}
\usepackage{tikz}
\usepackage{pgfplots}
\usepackage{tkz-euclide}

\pgfplotsset{compat=1.10}
\usepgfplotslibrary{fillbetween}
\usetikzlibrary{patterns, intersections, calc, angles, arrows, automata, positioning, through, shadings}
\pgfdeclarelayer{pre main}

\makeatletter
\newsavebox{\measure@tikzpicture}
\NewEnviron{scaletikzpicturetowidth}[1]{%
	\def\tikz@width{#1}%
	\begin{lrbox}{\measure@tikzpicture}%
		\BODY
	\end{lrbox}%
	\pgfmathparse{#1/\wd\measure@tikzpicture}%
	\BODY
}
\makeatother

\tikzset{
	state/.style={
		rectangle,
		rounded corners,
		draw=black, very thick,
		minimum height=2em,
		inner sep=2pt,
		text centered,
	},
}

\usepackage{aliascnt}

\theoremstyle{plain}
\newtheorem{theorem}{Theorem}[section]

\newaliascnt{lemma}{theorem}

\aliascntresetthe{lemma}

\newaliascnt{proposition}{theorem}

\aliascntresetthe{proposition}

\newaliascnt{corollary}{theorem}

\aliascntresetthe{corollary}

\newaliascnt{conjecture}{theorem}

\aliascntresetthe{conjecture}

\newaliascnt{axiom}{theorem}

\aliascntresetthe{axiom}

\theoremstyle{definition}
\newaliascnt{definition}{theorem}

\aliascntresetthe{definition}

\newtheorem*{notation*}{Notation}

\newtheorem*{theorem*}{Theorem}
\newtheorem*{corollary*}{Corollary}

\theoremstyle{remark}
\newaliascnt{remark}{theorem}
\newtheorem{remark}[remark]{Remark}
\aliascntresetthe{remark}

\numberwithin{equation}{section}

\usepackage[
backend=bibtex,     
style=numeric,
sorting=nty,
maxbibnames=50,
giveninits=true
]{biblatex}
\usepackage{csquotes}

\apptocmd{\thebibliography}{\fontsize{11}{15}\selectfont}{}{}%
\renewbibmacro{in:}{\ifentrytype{article}{}{}}
\DeclareFieldFormat[article]{volume}{\textbf{#1}}
\DeclareFieldFormat[article]{title}{\textit{#1}}
\DeclareFieldFormat[article]{journaltitle}{#1}
\DeclareFieldFormat[article]{number}{\textbf{#1}}
\renewbibmacro*{volume+number+eid}{%
	\printfield{volume}%
	\setunit*{\textbf{\addcolon}}%
	\printfield{number}\setunit{\addcomma\space}%
	\printfield{eid}}

\newcommand{\R}{\mathbb{R}}

\newcommand{\e}{\varepsilon}

\renewcommand{\Im}{\rm Im\,}

\newcommand{\n}{\mathbf{n}}

\newcommand{\adjustedaccent}[1]{%
	\mathchoice{}{}
	{\mbox{\raisebox{-.5ex}[0pt][0pt]{$\scriptstyle#1$}}}
	{\mbox{\raisebox{-.35ex}[0pt][0pt]{$\scriptscriptstyle#1$}}}
}
\newcommand\smileacc[1]{\overset{\adjustedaccent{\smallsmile}}{#1}}
\newcommand\frownacc[1]{\overset{\adjustedaccent{\smallfrown}}{#1}}

\definecolor{myred}{rgb}{0.9,0,0}

\definecolor{vargreen}{rgb}{0.0, 0.5, 0.0}

\renewcommand{\rho}{\varrho}
\renewcommand{\theta}{\vartheta}

\usepackage{hyperref} 
\hypersetup{colorlinks=true, linkcolor=blue, citecolor=red}

\usepackage[capitalise, nameinlink, noabbrev]{cleveref}

\crefname{lemma}{lemma}{lemmas}
\Crefname{lemma}{Lemma}{Lemmas}

\crefname{proposition}{proposition}{propositions}
\Crefname{proposition}{Proposition}{Propositions}

\crefname{corollary}{corollary}{corollaries}
\Crefname{corollary}{Corollary}{Corollaries}

\crefname{definition}{definition}{definitions}
\Crefname{definition}{Definition}{Definitions}

\crefname{remark}{remark}{remarks}
\Crefname{remark}{Remark}{Remarks}

\crefname{axiom}{axiom}{axioms}
\Crefname{axiom}{Axiom}{Axioms}

\crefname{conjecture}{conjecture}{conjectures}
\Crefname{conjecture}{Conjecture}{Conjectures}

\crefname{theorem}{theorem}{theorems}
\Crefname{theorem}{Theorem}{Theorems}

\begin{document}
\title{\textsc{On the local minimizers of the nematic surfaces energy functional}}
\author{\textsc{G.\ Bevilacqua}$^1$\thanks{\href{mailto:giulia.bevilacqua@unive.it}{\texttt{giulia.bevilacqua@unive.it}}}\,\,\,$-$\,\, \textsc{C.\ Lonati}$^2$\thanks{\href{mailto:clonati@sissa.it}{\texttt{clonati@sissa.it}}}\,\,\,$-$\,\, \textsc{L.\ Lussardi}$^3$\thanks{\href{mailto:luca.lussardi@polito.it}{
\texttt{luca.lussardi@polito.it}}}\,\,\,$-$\,\,\textsc{A.\  Marzocchi}$^4$\thanks{\href{mailto:alfredo.marzocchi@unicatt.it}{
\texttt{alfredo.marzocchi@unicatt.it}}}
\bigskip\\
\normalsize$^1$ Dipartimento di Scienze Molecolari e dei Nanosistemi, Università Ca' Foscari di Venezia, \\
\normalsize Campus Scientifico, Via Torino 155, I-30170, Venezia Mestre, Italy.\\
\normalsize$^2$ mathLab, Mathematics Area, SISSA, Via Bonomea 265,  34136 Trieste, Italy.\\
\normalsize$^3$  DISMA, Politecnico di Torino, c.so Duca degli Abruzzi 24, I-10129 Torino, Italy.\\
\normalsize$^4$ Dipartimento di Matematica e Fisica ``N. Tartaglia", Università Cattolica del Sacro Cuore\\
\normalsize and\\
\normalsize Centro di ricerca per le applicazioni della matematica e dell'informatica (MATHEX),\\
\normalsize via della Garzetta 48, I-25133 Brescia, Italy
}
\date{}

\maketitle

\begin{abstract}
\noindent We investigate the stability of the extremals of an energy functional associated to a nematic surface. We consider the nematic film introduced in \cite{bevilacqua2026existence}, a surface of revolution spanning two coaxial rings of radius $r$ placed at distance $2h$, whose energy involves a nematic contribution, expressed in terms of the surface gradient, and an area term due to surface tension. In \cite{bevilacqua2026existence}, assuming that the nematic director is tangent to the surface and aligned with its parallels, we proved  existence and uniqueness of the minimizer and we provided its geometric characterization for small values of the geometric aspect ratio $\sfrac{h}{r}$, for every value of the ratio $c$ between the nematic constant and the surface tension.  Here, by analyzing the second variation of the energy functional and using the Jacobi theory, we prove that, for every value of $c$ and $\sfrac{h}{r}$, there exists at least one local minimizer. 
\end{abstract}

\bigskip
\bigskip

\textbf{Mathematics Subject Classification (2020)}: 49J05, 49Q10, 76A15

\textbf{Keywords}: nematic surfaces, stability of extremals,  second variation, Jacobi equation, conjugate points.

\bigskip

\tableofcontents

\section{Introduction}
Within the theory of liquid crystals, free surfaces endowed with nematic crystals are an interesting and promising field of research. Presenting a sort of fluid behaviour, they tend to minimize their area because of surface tension effects, but the energy connected to the nematic director is not always minimal on area-minimizing surfaces, so that a sort of competition takes place. Perhaps, the simplest case where a surface minimizing the area is not flat is the catenoid, a surface of revolution spanning two equal parallel coaxial circles. Moreover, this problem has also a degenerate solution consisting only of the two circles (the so-called Goldschmidt solution). By the introduction of the nematic energy, the problem becomes more complicated but preserves some similarities with the original non-nematic one.

By the physical side, among all energies one can attach to a liquid crystal, the simplest  is the Frank-Oseen one (with the one-constant approximation), based on the gradient of the nematic director $\n$, a vector field along which the nematic molecules tend to align. In the case of surfaces, though, the gradient of a vector field is not so elementary as in the three-dimensional case, and above all, it is strongly influenced by the form of the surface, i.e. by the solution of the problem. In this sense, the most natural adaptation of the gradient on a surface is the surface gradient, even if the first attempt in this case \cite{giomi2012hyperbolic} considered only the covariant derivative, perhaps as an inspiration due to the curvature of the surface. Later, in \cite{napoli2018influence}, the case of the surface gradient has been considered, in which also some explicit solutions have been found.

The functional we study is therefore given by
\begin{equation}
\label{eq:funzionale_generale}
    \mathcal{E}(\n, S)=\int_S \left(\gamma+\frac{\kappa}{2}|\nabla_S \n|^2\right)dA.
\end{equation}
and its adaptation to the case of a surface of revolution with profile $\rho$ spanning two parallel equiaxial circles of radius $r$ placed at a distance $2h$ is given by
\begin{equation}
\label{eq:funzionale}
    \mathcal{E}(\rho)=\bigintsss_{-h}^h\left(\rho + \frac{c}{\rho}\right)\sqrt{1+(\rho')^2} \,dx,
\end{equation}
where
$$
c := \frac{\kappa}{2 \gamma}
$$
accounts for the interaction between the surface tension $\gamma$ and the nematic constant $\kappa$. If $\kappa=0$, one recovers the usual area integral and the catenoid.

After a careful study of the covariant derivative case \cite{bllm}, we examined the solution found in \cite{napoli2018influence} to ascertain existence in the appropriate functional spaces using the techniques of the Calculus of Variations, contained in \cite{bevilacqua2026existence}. There, we established the existence of a unique minimizer of the energy functional \eqref{eq:funzionale} for every $c$ and for small values of $\sfrac{h}{r}$ (the aspect ratio of the problem) and of several extremals for various values of the parameters $\sfrac{h}{r}$ and small values of $c$. 

By a numerical analysis of the problem, Napoli and Vergori found in \cite{napoli2018influence} that in some intervals of the parameters three solutions (extremals) appear, which for special values of the parameters collapse into two or one. The natural question is then to establish which of them are (local) minimizers of the energy, which is experimentally related to a stability (and therefore observability) of the corresponding configuration.

In the present work, we then investigate the minimality of the extremals using the Jacobi theory for functionals, which, although quite classical, is sketched 
at the beginning of the paper. We work in the setting presented in \cite{bevilacqua2026existence}, so the revolution surface with profile $\rho$ attaches to the two circles, the nematic energy is computed through the surface gradient, and the nematic director is constrained to be tangent to the surface and
aligned with its parallels.

The main result consists of a complete characterization of the minimality or not of the extremals of the functional \eqref{eq:funzionale} for all possible combinations of the parameters $\sfrac{h}{r}$ and $c$. Some of them are very tricky, because they require an analysis up to the fourth derivatives of the functional, being although very special combinations of coefficients. Specifically, we obtain the existence of at least a local minimizer for every value of $c$ and $\sfrac{h}{r}$. In particular, we stress that while in \cite{bevilacqua2026existence} the minimizer was obtained just for small values of $\sfrac{h}{r}$ (namely when the catenary is well-defined), this work gives the important insight that an equilibrium configuration is well-defined for every geometric aspect ratio of the system, as soon as $c>0$, i.e. the nematic is present. 

The plan of the paper is as follows:  in \Cref{sec:theory} the theory for the study of local minimizers is revised. In \Cref{sec:analysis}, we recall the main findings obtained for the minimizer and extremals of \eqref{eq:funzionale}. Then,  we state the main result and carry out the complete characterization of the extremals. 

\section{Local minimizers: classical theory}
\label{sec:theory}

   In this section we recall some general results on (weak) local minimizers of some first order integral functionals of the Calculus of Variations. For details we refer to \cite{GF} and \cite{GH}.

Let $a,b,u_a,u_b\in \R$ with $a<b$, let 
\[
\mathcal C=\left\{u \in C^1([a,b]): u(a)=u_a,\,u(b)=u_b\right\}
\]
and let $\mathcal F \colon \mathcal C \to \R$ be given by 
   \[
   \mathcal F(u)=\bigintssss_a^bf(u,u')\,dx
   \]
   where $f =f(\xi,p)\colon \R \times \R \to \R$ is a smooth lagrangian. Let $u\in \mathcal C$. We say that $u$ is a {\it (weak) local minimizer of $\mathcal F$} if there is $r>0$ such that $\mathcal F(u)\le \mathcal F(v)$ for any $v\in \mathcal C$ with $\|u-v\|_{C^1(a,b)}<r$. Notice that if $u\in \mathcal C$ and $\varphi \in C^1([a,b])$ satisfies $\varphi(a)=\varphi(b)=0$ then $u+t\varphi\in \mathcal C$ for any $t\in \R$. We call $\varphi$ an {\it admissible variation of $u$}. For any $u\in \mathcal C$ and for any $\varphi$ admissible variation of $u$ let 
   \[
   \delta \mathcal F(u,\varphi)=\frac{d}{d\e}\mathcal F(u+t\varphi)_{|_{\e=0}}, \quad \delta^2 \mathcal F(u,\varphi)=\frac{d^2}{d\e^2}\mathcal F(u+t\varphi)_{|_{\e=0}}
   \]
called, respectively, the {\it first variation} and the {\it second variation} of $\mathcal F$ in $u$ with respect to $\varphi$. It is easy to see, integrating by parts, that 
\[
\delta \mathcal F(u,\varphi)=\bigintssss_a^b (f_\xi(u,u')-(f_p(u,u'))')\varphi\,dx.
\]
A function $u\in \mathcal C$ is said to be an {\it extremal} of $\mathcal F$ if $\delta \mathcal F(u,\varphi)=0$ for all $\varphi$ admissible variations of $u$. 
Since this holds true for any admissible variation $\varphi$ of $u$ we can infer that
\[
f_\xi(u,u')-(f_p(u,u'))'=0, \quad \text{on $(a,b)$}
\]
which is the so called {\it Euler-Lagrange equation of $\mathcal F$}; by definition, any extremal of $\mathcal F$ is a solution of the Euler-Lagrange equation of $\mathcal F$. If $f$ has suitable growth conditions we can well define the {\it Euler-Lagrange operator of $\mathcal F$} as the operator $\mathcal L$ defined on proper Sobolev functions and given by 
\[
\mathcal L(u)=f_\xi(u,u')-(f_p(u,u'))'.
\]
Let $u\in \mathcal C$. Let 
\[
P_u=f_{pp}(u,u'), \quad Q_u=f_{\xi\xi}(u,u')-(f_{\xi p}(u,u'))'.
\]
It is possible to see that for any $\varphi$ admissible variation of $u$ we have
\begin{equation}\label{var_seconda}
\delta^2\mathcal F(u,\varphi)=\bigintssss_a^bP_u(\varphi')^2+Q_u\varphi^2\,dx.
\end{equation}

\begin{theorem}\label{suff1}
Let $u\in \mathcal C$ be an extremal of $\mathcal F$. Assume that there exists $k>0$ such that 
\[
\delta^2\mathcal F(u,\varphi)\ge k\bigintsss_a^b(\varphi^2+(\varphi')^2)\,dx
\]
for any $\varphi$ admissible variation of $u$. Then $u$ is a local minimizer of $\mathcal F$.
\end{theorem}

Consider the so called {\it Jacobi equation of $\mathcal F$ along $u$},
\begin{equation}\label{eq:jacobi}
-(P_uy')'+Q_uy=0, \quad \text{on $(a,b)$}.
\end{equation}
Like for the Euler-Lagrange operator, we can well define the {\it Jacobi operator of $\mathcal F$ along the extremal $u$} as the operator $\mathcal J(u)$ defined on proper Sobolev functions and given by 
\[
\mathcal J(u)(y)=-(P_uy')'+Q_uy.
\]
Notice that formally we have $\mathcal L'(u)=\mathcal J(u)$. 

Fix $u \in \mathcal C$ be an extremal of $\mathcal F$. We first observe that $v=u'$ is a solution of the Jacobi equation of $\mathcal F$ along $u$. Indeed, differentiating the Euler-Lagrange equation it turns out that $-(P_uv')'+Q_uv=0$. Moreover, assume to have a family $(u_k)_{k\in \R}$ of solutions of the Euler-Lagrange equation of $\mathcal F$, smooth with respect to $k$ and such that $u_{k_0}=u$ for some $k_0\in \R$. Let 
\[
w=\frac{\partial u_k}{\partial k}_{\big|_{k=k_0}}.
\]
Then $w$ is also a solution of the Jacobi equation of $\mathcal F$ along $u$. Indeed, putting $u_k$ in the Euler-Lagrange equation of $\mathcal F$ we get
\[
f_\xi(u_k,u_k')-(f_p(u_k,u_k'))'=0
\]
from which, differentiating with respect to $k$,
\[
-\left(f_{pp}(u_k,u_k')\frac{\partial u_k'}{\partial k}\right)'+\left(f_{\xi\xi}(u_k,u_k')-(f_{\xi p}(u_k,u_k'))'\right)\frac{\partial u_k}{\partial k}=0.
\]
Specializing in $k=k_0$ we deduce that $-(P_uw')'+Q_uw=0$.
Finally, observe that if $W=vw'-v'w$ and $V=P_uW$ then 
\begin{equation}\label{wronskian}
    V'=P_u'W+P_uW'=-(P_uv')'w+(P_uw')'v=Q_uvw-Q_uwv=0.
\end{equation}
This means that $V$ is constant. As a consequence, if  $P_u>0$ then either $W=0$ or $W$ has the same sign everywhere. When $W\ne 0$ the functions $v,w$ are linearly independent. In this case, the general integral of the Jacobi equation is given by 
\[
y=c_1v+c_2w, \quad c_1,c_2 \in \R.
\]
Let $\bar a>a$. We say that $\bar a$ is {\it conjugate to $a$} if the problem
\begin{equation}\label{conj}
\left\{\begin{array}{ll}
\mathcal J(u)(y)=0\\
\\
y(a)=y(\bar a)=0
\end{array}\right.
\end{equation}
has a non-zero solution. Observe that if $b$ is conjugate to $a$ and $y$ is a corresponding solution of \eqref{conj} then $\delta^2\mathcal F(u,y)=0$. Indeed, using \eqref{var_seconda} we have, integrating by parts, 
\[
\begin{aligned}
\delta^2\mathcal F(u,y)&=\bigintssss_a^bP_u(y')^2+Q_uy^2\,dx\\
&=\bigintssss_a^by\left(-(P_uy')'+Q_uy\right)\,dx=0.
\end{aligned}
\]
This means that any solution of the system \eqref{conj} is in the kernel of the second variation.

We are now ready to state the main results of this section, and precisely a necessary and a sufficient condition to have the local minimality of an extremal of $\mathcal F$.

\begin{theorem}{\bf(Jacobi's necessary condition)}\label{nec}
Let $u\in \mathcal C$ be a local minimizer of $\mathcal F$. Assume that $P_u>0$. Then, the interval $(a,b)$ contains no points conjugate to $a$. 
\end{theorem}

\begin{theorem}{\bf(Jacobi's sufficient condition)}\label{suff2}
Let $u\in \mathcal C$ be an extremal of $\mathcal F$. Assume that $P_u>0$. Moreover, assume that the interval $[a,b]$ contains no points conjugate to $a$. Then $u$ is a local minimizer of $\mathcal F$.
\end{theorem}

\begin{remark}
If the interval $(a,b)$ contains no points conjugate to $a$ and $b$ is conjugate to $a$ then it cannot be decided without ad hoc discussion if $u$ is a local minimizer or not. 
\end{remark}

\section{Local minimizers of \texorpdfstring{$\mathcal{F}_c$}{Fc}}
\label{sec:analysis}

We recall the main parameters involved in the problem and the result proved in \cite{bevilacqua2026existence}.

Let $h,r>0$ be the geometric parameters of the problem, denoting respectively half of the distance and the radius between the two coaxial circles to which the surface attaches. Let $c\ge 0$ and let $\mathcal{F}_c$ be the functional given by 
\begin{equation*}
     \mathcal{F}_c(\rho)=\bigintsss_{-h}^hf(\rho)\sqrt{1+(\rho')^2}\,dx,\ 
\end{equation*}
where 
\[
f(s)=s+\frac{c}{s}
\]
and $\rho(x)$, $x\in[-h,h]$ is the profile of the revolution nematic surface, with $\rho(\pm h)=r$.
Let $m>0$ be such that $\sfrac{1}{m}$ is the unique value of $k$ for which the equation
$$
\frac{1}{\xi \cosh \frac{1}{\xi}}=k
$$
has a unique solution on $(0,+\infty)$.
Let $\Xi$ be the unique positive solution of the equation 
\[
\Xi \tanh \frac{1}{\Xi}+\text{sech}^2\frac{1}{\Xi}=\Xi 
\]
and let 
\begin{equation*}
    \omega=\frac{1}{\Xi\cosh(\sfrac{1}{\Xi})}. 
\end{equation*}
 It holds $\sfrac{1}{m}\simeq 0.663$ and $\omega\simeq 0.528$. 
We remark that for $\sfrac{h}{r}<\omega$ the catenoid defined as
\begin{equation*}
 \left\{
 \begin{aligned}
    [-h,h]&\to \R\\
 x &\mapsto\rho_0(x)=\Pi_0\cosh\frac{x}{\Pi_0}
 \end{aligned}
 \right.
\end{equation*}
is the unique minimizer of the energy functional $\mathcal{F}_c$ for $c=0$, namely the classical area functional. For $\sfrac{h}{r}\in(\omega,\sfrac{1}{m})$, the catenoid is still defined but the unique minimizer is the Goldschmidt solution, that prevails also for $\sfrac{h}{r}>\sfrac{1}{m}$, where the catenoid is not defined.
In \cite{bevilacqua2026existence}, the following theorem has been proved.

\begin{theorem}\label{thm_existence}
Under the geometric condition
\begin{equation}\label{cond_catenaria}
\frac{h}{r}\le \omega,
\end{equation} 
the functional $\mathcal F_c$ admits a unique minimizer $\rho_c \in X$, where 
$$X:=\left\{\rho \in W^{1,1}(-h,h) : \rho> 0,\,\rho(-h)=\rho(h)=r\right\}.$$
 Moreover, the following complete characterization of the minimizer $\rho_c$ holds true.
\begin{itemize}
\item[a)] If $c<r^2$, in the equation 
\begin{equation*}
\cosh\frac{2h}{E}=\frac{2r^2-E^2+2c}{E\sqrt{E^2-4c}},
\end{equation*}
there exists only one solution $\smileacc{E}(c)>\Pi_0(h,r)$ and 
\[
\rho_c(x)=\sqrt{
    \frac{\smileacc{E}}{2}\sqrt{\smileacc{E}^2-4c}\cosh\frac{2x}{\smileacc{E}}+\frac{\smileacc{E}^2}{2}-c}.
\]
In this case, $\rho_c\in C^\infty([-h,h])$, it is even, strictly convex and $\rho_0<\rho_c<r$ on $(-h,h)$.
\item[b)] If $c=r^2$, then $\rho_c(x)=r$ for all $x \in [-h,h]$.
\item[c)] If $c>r^2$, the equation 
\begin{equation*}
\cosh\frac{2h}{E}=\frac{-2r^2+E^2-4c}{E\sqrt{E^2-4c}}
\end{equation*}
has a unique solution $\frownacc{E}(c)$ which is positive and 
\[
\rho_c(x)=\sqrt{
    -\frac{\frownacc{E}}{2}\sqrt{\frownacc{E}^2-4c}\cosh\frac{2x}{\frownacc{E}}+\frac{\frownacc{E}^2}{2}-c}.
\]
In this case, $\rho_c\in C^\infty([-h,h])$, it is even, strictly concave and $r<\rho_c<\rho_\infty$ on $(-h,h)$ where 
$$\rho_\infty(x)=\sqrt{h^2+r^2-x^2}.$$
Moreover, $\rho_c\to \rho_\infty$ uniformly on $[-h,h]$ as $c\to +\infty$. 
\end{itemize}
Finally, $\rho_{c_1}<\rho_{c_2}$ on $(-h,h)$ whenever $c_1<c_2$.
\end{theorem}
 
Since $\mathcal{F}_c$ does not explicitly depend on $x$, we have that there exists a constant $E= E(c)>0$ such that
\begin{equation}
\label{e:integrale_primo}
\rho+\frac{c}{\rho}=E\sqrt{1+(\rho')^2}.
\end{equation}
In particular, since the extremals $\rho_c$ of $\mathcal{F}_c$ are even and $\rho'_c(0)=0$, it holds 
$$E=\rho_c(0)+\frac{c}{\rho_c(0)}.$$
We also proved that if $c=r^2$, $\rho(x)=\sqrt{c}$; if $c>r^2$, it holds $\rho(x)<\sqrt{c}$, while if $c<r^2$, it follows  $\sqrt{c}<\rho(x)<r$. In this last regime it can be also noticed that
$$
2\sqrt{c}<E<r+\frac{c}{r}.
$$
Furthermore, the Euler-Lagrange equation for the problem is
 \begin{equation}
    \label{bvp1}
        \left\{
        \begin{aligned}
            &\rho''=\frac{(\rho^2-c)(1+(\rho')^2)}{\rho(\rho^2+c)},\\
            &\rho(-h)=r,\\
            &\rho(h)=r.
        \end{aligned}\right.
    \end{equation}
We are now in position to state the main result of the paper, that is the following theorem.

\begin{theorem}\label{main}
For any $c>0$ the functional $\mathcal F_c$ has at least a local minimizer. More precisely, there exists $c^\ast \in (0,r^2)$, with $c^*=\gamma^*r^2$, $\gamma^*\sim 0.0257$, and there exist $\lambda_i=\lambda_i(c,h,r)$ for $i=1,2$ with $\lambda_1<\lambda_2$ and $\lambda_2>\sfrac{1}{m}$ such that the following hold true.
\begin{itemize}
    \item[\rm(a)] Let $c\in (0,c^\ast)$.
    \begin{itemize}
    \item[\rm(a1)] If $\sfrac{h}{r}<\lambda_1$ the functional $\mathcal F_c$ admits a unique extremal, which is a local minimzer;
    \item[\rm(a2)] If $\sfrac{h}{r}=\lambda_1$ the functional $\mathcal F_c$ has two extremals $\rho_c^{(1)}\le \rho_c^{(2)}$ and $\rho_c^{(2)}$ is a local minimizer;
    \item[\rm(a3)] If $\lambda_1<\sfrac{h}{r}<\lambda_2$,  the functional $\mathcal F_c$ has three extremals $\rho_c^{(1)}\le \rho_c^{(2)}\le \rho_c^{(3)}$ and both $\rho_c^{(1)}$ and $\rho_c^{(3)}$ are local minimizers; 
    \item[\rm(a4)] If $\sfrac{h}{r}=\lambda_2$ the functional $\mathcal F_c$ has two extremals $\rho_c^{(1)}\le \rho_c^{(2)}$ and $\rho_c^{(1)}$ is a local minimizer;
    \item[\rm(a5)] If $\sfrac{h}{r}>\lambda_2$ the functional $\mathcal F_c$ has a unique extremal which is a local minimizer.
    \end{itemize}
    \item[\rm(b)] If $c\ge c^\ast$ the functional $\mathcal F_c$ has a unique extremal which is a local minimizer.
\end{itemize}
\end{theorem}
We will show at the end of the section that it holds 
$$
\lambda_i=
\frac{e_i(e_i^2-2\gamma(\gamma+1))}
{(e_i^2-4\gamma)\sqrt{(\gamma+1)^2-e_i^2}},\quad \text{for $i=1$ or $i=2$},
$$
with $\gamma=\sfrac{c}{r^2}$, $e=\sfrac{E}{r}$ and 
with $e_1<e_2$ the two solutions (possibly coincident) of
$$
\frac{2(e^2-2\gamma(\gamma+1))}
{(e^2-4\gamma)\sqrt{(\gamma+1)^2-e^2}}=\operatorname{arccosh}\frac{2(\gamma+1)-e^2}{e\sqrt{e^2-4\gamma}}.
$$

\begin{figure}[htbp]
    \centering
    \includegraphics[width=0.75\linewidth]{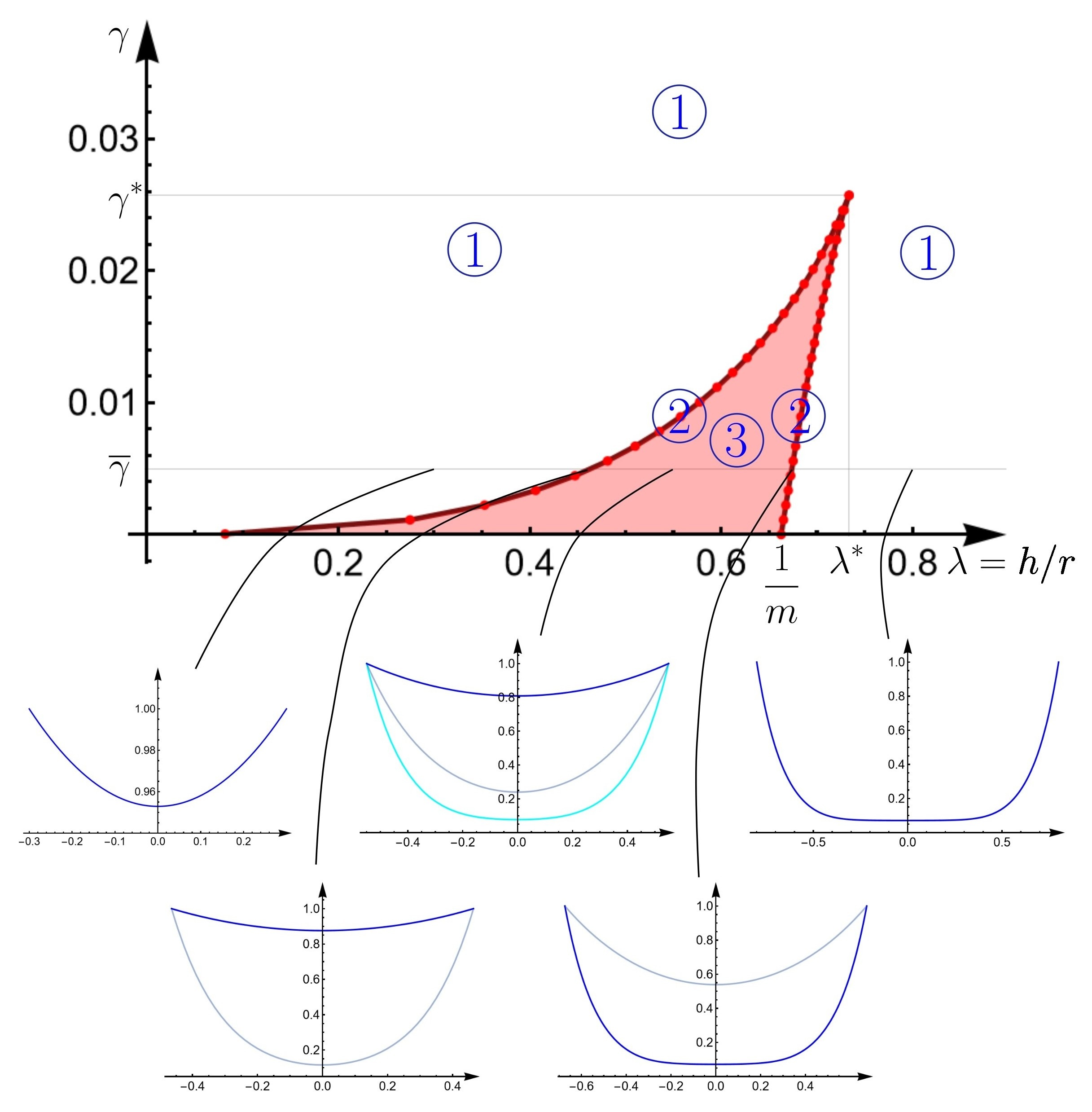}
    \caption{Summary of the results of \Cref{main}. For every couple of parameters $(\lambda,\gamma)$, we show the number of extremals for $\mathcal{F}_c$ and in particular the local minimizers for $\overline{\gamma}\in (0,\gamma^*)$.}
    \label{fig:riassunto}
\end{figure}

To clarify the behaviour of the system when the parameters $c$ and $\sfrac{h}{r}$ vary, we provide in  \Cref{fig:riassunto} a summary of our results.
In the upper part of the picture, we plot on the axes $\gamma=\sfrac{c}{r^2}$ versus $\lambda=\sfrac{h}{r}$. For every couple of parameters $(\lambda,\gamma)$, we show in blue the number of extremals of the functional.
If $\gamma>\gamma^*$, for every $\sfrac{h}{r}$ we have only one local minimizer, that is the unique minimizer of the functional. For $\gamma=\gamma^*\sim 0.0257$ and $\lambda\neq \lambda^*$, again we have only one local minimizer. For $\gamma=\gamma^*$ and    $\lambda=\lambda^*\sim 0.733$, it turns out from a more specific treatment that we have a local minimizer. For $\gamma<\gamma^*$, we can identify (not analytically) two curves $\gamma_1(\lambda)$ and $\gamma_2(\lambda)$ (dark red ones), obtained by interpolation from the red dots, which are computed from the heights (at the corresponding values of $\gamma$) of the stationary points of the curves in Figure 5.3 of \cite{bevilacqua2026existence}. The curves $\gamma_1(\lambda)$ and $\gamma_2(\lambda)$ allow to distinguish different regimes: at a fixed $\gamma=\overline{\gamma}$, we denote with $\lambda_1$ and $\lambda_2$ the abscissas of the intersections between $\gamma=\overline{\gamma}$ and $\gamma_1(\lambda)$ and $\gamma_2(\lambda)$ respectively. Then, for $\lambda\in (0,\lambda_1)$ and $\lambda>\lambda_2$ we have a unique extremal of the functional, for $\lambda=\lambda_1,\lambda_2$ two extremals, for $\lambda\in (\lambda_1,\lambda_2)$ three extremals (red shaded area). For $\gamma=0$, namely the case of the catenary, we have two critical points (catenaries) for $\lambda<\sfrac{1}{m}$, of which one is a local minimizer (the highest). For $\lambda>\sfrac{1}{m}$ the catenaries do not exist. For $\lambda=\sfrac{1}{m}$ we have a degenerate situations where the two catenaries collapse in one. 

In the lower part of the figure, we emphasize the characterization for the case $c\in(0,c^*)$, namely $\gamma\in(0,\gamma^*)$: without losing in generality, for $\gamma=\overline{\gamma}=0.005$, we show the  extremals of $\mathcal{F}_c$, taking in the order $\lambda=0.3,\lambda_1\sim 0.464,0.55,\lambda_2\sim 0.674,0.8$. From left to right we have the five cases presented in  \Cref{main} with in the order: a unique local minimizer in blue; two extremals, with the highest one in blue that is the local minimizer and the other in gray; three extremals, with the highest one in blue that is a local minimizer, the lowest one in light blue that is a local minimizer  and the third one in gray; two extremals, with the lowest one in blue that is the local minimizer and the other in gray; a unique local minimizer in blue. We notice also that, as will be proven later, $\lambda_1<\lambda_2$   for all $\gamma$, and $\lambda_2>\sfrac{1}{m}$ for all $\gamma$.

We fix an extremal $\rho_c^{(i)}$; let $E_c^{(i)} \in \R$ be given by \eqref{e:integrale_primo}. For simplicity of notation, we denote $\rho_c=\rho_c^{(i)}$ and $E_c=E_c^{(i)}$.
Let $\varphi$ be an admissible variation of $\rho_c$. Then, using \eqref{var_seconda} we obtain 
\[
\delta^2\mathcal F_c(\rho_c,\varphi)=\bigintssss_{-h}^h \frac{E^3\rho_c^2}{(c+\rho_c^2)^2}(\varphi')^2+\frac{E(c^2+4\rho_c^2-\rho_c^4)}{\rho_c^2(c+\rho_c^2)^2}\varphi^2\,dx.
\]
Notice that, since $\rho_c\in C^0([-h,h])$,  
\[
P_{\rho_c}=\frac{E^3\rho_c^2}{(c+\rho_c^2)^2}\in L^\infty(-h,h), \quad Q_{\rho_c}=\frac{E(c^2+4\rho_c^2-\rho_c^4)}{\rho_c^2(c+\rho_c^2)^2}\in L^\infty(-h,h).
\]
Moreover, since $\rho_c>0$ there exists $p_c>0$ such that $P_{\rho_c}\ge p_c$. The rest of the section is dedicated to the proof of \Cref{main}. 

\subsection{The case \texorpdfstring{$c \ge r^2$}{cr2} }
When $c\ge r^2$, since $r\le \rho_c\le \sqrt c$ on $[-h,h]$ we get 
\[
Q_{\rho_c}\ge \frac{r^2}{c^3}.
\]
Hence, setting 
\[
k=\min\left\{p_c,\frac{r^2}{c^3}\right\}>0
\]
we are in position to apply \Cref{suff1}, from which we deduce that $\rho_c$ is a local minimizer of $\mathcal F_c$.

 
\subsection{The case \texorpdfstring{$0<c<r^2$}{c<r2} }
In this section we will essentially apply \Cref{suff2}. In the following, $c$ is fixed. We divide the proof into several steps. 


\null
\noindent
{\sl Step 1: Study of the Euler-Lagrange and Jacobi operators of $\mathcal F_c$.} We study some properties of the Euler-Lagrange operator of $\mathcal F_c$ as well as of the Jacobi operator of $\mathcal F_c$ along $\rho_c$. First of all, let 
\[
X=H^2(-h,h) \cap H^1_0(-h,h).
\]
Then $X$ is a  Hilbert space with respect to the $H^2$-scalar product. We can well define the Euler-Lagrange operator $\mathcal L_c$ of $\mathcal F_c$ and it turns out that $\mathcal L_c \colon X_r \to L^2(-h,h)$ where 
\[
X_r=(r+X) \cap \{\rho \in X:\rho>0\}.
\]
Indeed, it is sufficient to observe that for any $\rho \in X_r$  
\[
\mathcal L_c(\rho)=\left(1-\frac{c}{\rho}\right)\sqrt{1+(\rho')^2}-\left(\left(\rho+\frac{c}{\rho}\right)\frac{\rho'}{\sqrt{1+(\rho')^2}}\right)'\in L^2(-h,h).
\]
Moreover, $\mathcal L_c$ is of class $C^\infty$ on the affine space $X_r$ and $\mathcal L_c'(\rho_c)\colon X\to L^2(-h,h)$ is precisely the Jacobi operator of $\mathcal F_c$ along $\rho_c$, namely $\mathcal L'(\rho_c)=\mathcal J_c=\mathcal J(\rho_c)$. Observe that indeed $X$ is the tangent space of $X_r$ at any $\rho \in X_r$. We also notice that $\mathcal J_c$ can be seen as a linear operator from $L^2(-h,h)$ to $L^2(-h,h)$ with domain $D(\mathcal J_c)=X$. 

We claim that $\mathcal J_c$ is a self-adjoint operator on $L^2(-h,h)$. First of all, let us prove that $\mathcal J_c$ is symmetric, that is for any $y,z\in X$ we have 
\[
\langle \mathcal J_c(y),z\rangle_{L^2}=\langle y,\mathcal J_c(z)\rangle_{L^2}.
\]
Indeed, integrating by parts we have   
\[
\langle \mathcal J_c(y),z\rangle_{L^2}=\bigintsss_{-h}^h(-(P_{\rho_c}y')'+Q_{\rho_c}y)z\,dx=\bigintsss_{-h}^h(-(P_{\rho_c}z')'+Q_{\rho_c}z)y\,dx=\langle y,\mathcal J_c(z)\rangle_{L^2}.
\]
Next, remember that $P_{\rho_c}\ge p_c>0$ and that $P_{\rho_c},Q_{\rho_c}\in L^\infty(-h,h)$. Then, for $\lambda>0$ sufficiently large the quadratic form induced by the symmetric bilinear form given by 
\[
\mathcal Q(y,z)=\bigintsss_{-h}^h(P_{\rho_c}y'z'+Q_{\rho_c}yz)+\lambda yz\,dx, \quad y,z\in H^1_0(-h,h),
\]
is coercive: for a suitable constant $M>0$ we have
\begin{equation}\label{coerciva}
\mathcal Q(y,y) \ge M\|y\|^2_{H^1}.
\end{equation}
The Lax-Milgram Lemma now implies that the equation 
\[
-(P_{\rho_c}y')'+Q_{\rho_c}y+\lambda y=f
\]
has a unique solution for any $f\in L^2(-h,h)$. In particular, $P_{\rho_c}y'\in H^1(-h,h)$ which implies that $y\in X$. In other words, the operator $\mathcal J_c+\lambda I\colon X \to L^2(-h,h)$ is surjective. If $\mathcal J_c^\ast$ is the adjoint operator of $\mathcal J_c$ and $z\in D(\mathcal J_c^\ast)$ we let 
\[
f=\mathcal J(\rho_c)^\ast(z)+\lambda z.
\]
There exists a unique $y\in X$ such that $f=\mathcal J(\rho_c)(y)+\lambda y$. Therefore, using the symmetry of $\mathcal J_c$, for each $w\in X$ we obtain 
\[
\begin{aligned}
\langle \mathcal J(\rho_c)(w)+\lambda w,z-y\rangle_{L^2}&=\langle w,\mathcal J(\rho_c)^\ast(z)+\lambda z\rangle_{L^2}-\langle w,\mathcal J(\rho_c)(y)+\lambda y\rangle_{L^2}\\
&=\langle w,f\rangle_{L^2}-\langle w,f\rangle_{L^2}\\
&=0.
\end{aligned}
\]
Since $\mathcal J_c+\lambda I\colon X \to L^2(-h,h)$ is surjective from the previous computation we infer that 
\[
\langle v,z-y\rangle_{L^2}=0, \quad \forall v \in L^2(-h,h),
\]
from which $z=y \in D(\mathcal J_c)$. This means that $D(\mathcal J_c^\ast)\subseteq D(\mathcal J_c)$. The opposite inclusion is true since $\mathcal J_c$ is symmetric. As a consequence, $D(\mathcal J_c)=D(\mathcal J_c^\ast)$, and therefore $\mathcal J_c$ is self-adjoint.
\\
\\
{\sl Step 2: The Jacobi equation of $\mathcal F_c$ along $\rho_c$.} Let $v_c=\rho_c'$. Then, $v_c$ is a solution of the Jacobi equation of $\mathcal F_c$ along $\rho_c$. Notice now that $\{\rho(\cdot,c,E)\}_{E\in \R}$ is a family of solutions of the Euler-Lagrange equation of $\mathcal F_c$, smooth with respect to $E$. Hence, 
\begin{equation}\label{wc}
    w_c=\frac{\partial \rho}{\partial E}(\cdot,c,E_c)
\end{equation}
is still a solution of the Jacobi equation of $\mathcal F_c$ along $\rho_c$. The function $v_c$ is odd since it is the derivative of an even function, and non-zero on $[-h,h]\setminus\{0\}$. Moreover, $w_c$ is even, since 
$$
w_c(x)
=
\frac{
E_c
+\dfrac{E_c^2-2c}{\sqrt{E_c^2-4c}}\cosh\dfrac{2x}{E_c}
-\dfrac{x}{E_c}\sqrt{E_c^2-4c}\sinh\dfrac{2x}{E_c}
}{
2\rho_c(x)
}=w_c(-x).
$$
From \eqref{wronskian} we know that the quantity
$$
V_c=\frac{E_c^3\rho_c^2}{(c+\rho_c^2)^2}(v_c w_c'-v_c' w_c)
$$
is constant.
We can compute its value in $x=0$. Since 
\[
\begin{aligned}
w_c'(x)&=\frac{1}{2\rho_c(x)}
\left[\frac{E_c}{\sqrt{E_c^2-4c}}\sinh\frac{2x}{E_c}-\frac{2x\sqrt{E_c^2-4c}}{E_c^2}\cosh\frac{2x}{E_c}\right.\\
&\left.\qquad -\frac{\rho_c'(x)}{\rho_c(x)}\left(E_c+\frac{E_c^2-2c}{\sqrt{E_c^2-4c}}\cosh\frac{2x}{E_c}-\frac{x}{E_c}\sqrt{E_c^2-4c}\sinh\frac{2x}{E_c}
\right)\right],
\end{aligned}
\]
we have  $w_c'(0)=0$,
and knowing that $v_c(0)=0$ and that $v_c$ is odd, using the explicit expression \eqref{e:integrale_primo} of $E_c$ we easily obtain  $V_c=V_c(0)=-1$.
This means that the general integral of the Jacobi equation of $\mathcal F_c$ along $\rho_c$ is given by 
\[
y_c=Av_c+Bw_c, \quad A,B \in \R.
\]
Notice that if $y_c$ is a solution then also $\alpha y_c$ is a solution as well for each $\alpha\in \R$. Since we are looking for a non-zero solution with $y_c(-h)=0$ it is not restrictive to impose, for instance, also $y_c'(-h)>0$. The condition $y_c(-h)=0$ leads to $A v_c(-h)+B w_c(-h)=-Av_c(h)+Bw_c(h)=0$, that is $A=B \frac{w_c(h)}{v_c(h)}$ (notice that $v_c(h)\ne 0$). Without losing in generality, we can take $B=1$ and thus the general solution of the Jacobi equation with $y_c(-h)=0$ reads as
$$
y_c=
\alpha_hv_c+w_c, \quad \alpha_h=\frac{w_c(h)}{v_c(h)}.
$$
Moreover, 
$$y_c'(-h)=\alpha_hv_c'(-h)+w_c'(-h)=\frac{w_c(-h)v_c'(-h)-v_c(-h)w_c'(-h)}{v_c(h)}>0$$
since $V_c=-1$ and $v_c(h)>0$. 
For the same reason,  
\begin{equation}\label{mon}
\left(\frac{w_c}{v_c}\right)'=
\frac{w_c'v_c-w_c v_c'}{v_c^2}<0 \quad \text{on $[-h,h]\setminus \{0\}$}
\end{equation}
which implies that 
$$
\frac{w_c}{v_c}> \alpha_h,\quad \text{on $(0,h)$.}
$$
In particular, for  $x\in(-h,0)$ we have 
$$
y_c(x)=\alpha_hv_c(x)+w_c(x)=-\alpha_hv_c(-x)+w_c(-x)>0
$$
This means that there are no conjugate points to $-h$ on $(-h,0)$. Since $y_c(0)=w_c(0)>0$ also $x=0$ cannot be conjugate to $-h$. 

Notice now that 
$$
y_c(h)
=
\alpha_hv_c(h)+w_c(h)
=
2w_c(h)
=
\frac{G'(E_c)}{r}
$$
where  we have defined
\begin{equation}\label{G}
    G \colon \left(2\sqrt{c},r+\frac{c}{r}\right)\to\R, \quad G(E):=\frac{1}{2} E \sqrt{E^2-4 c} \cosh \frac{2 h}{E}-c+\frac{E^2}{2}-r^2.
\end{equation}
On $(0,h]$, we have
$$
\frac{y_c}{v_c}
=
\alpha_h+\frac{w_c}{v_c}.
$$
This quantity is strictly decreasing, since \eqref{mon} holds, 
so that the following conditions follow.
\begin{itemize}
    \item[(a)] If $G'(E_c)<0$, then $w_c(h)<0$ and thus $y_c$ vanishes in a point $x^*\in (0,h)$, therefore $x^*$ is a conjugate point to $-h$. 
    Then 
$\rho_c$ cannot be a local minimizer of $\mathcal F_c$, by \Cref{nec}.
\item[(b)] If $G'(E_c)>0$, then $w_c(h)>0$ and $y_c$ does not vanish in a point between $-h$ and $h$, which means that there are no conjugate points between $-h$ and $h$. By \Cref{suff2} the extremal $\rho_c$ is a local minimizer of $\mathcal F_c$.
\end{itemize}
It remains to analyze what happens if $G'(E_c)=0$, which is the most difficult case since the general theory does not apply directly. We focus only on the case 
\[
G''(E_c)=0, \quad G'''(E_c)>0
\]
since this will be the unique case when we will classify an extremal of $\mathcal F_c$ with $G'(E_c)=0$. 

Let $K_c={\rm Ker}\,\mathcal J_c$. Notice that $K_c={\rm span}\{w_c\}$. In particular, $K_c$ is a finite dimensional space. Since $\mathcal J_c$ is self-adjoint we have that ${\Im}(\mathcal J_c)=K_c^\perp$ is closed. Hence, we have the  topological decomposition 
\[
L^2(-h,h)=K_c\oplus K_c^\perp.
\]
Let $\mathcal P_c \colon L^2(-h,h)\to L^2(-h,h)$ be the orthogonal projection on $K_c^\perp$. Consider the equation
\[
\mathcal P_c\mathcal L_c(\rho_c+tw_c+w)=0, \quad t\in\R,\,w\in X.
\]
Since ${\mathcal J_c}_{|_{K_c^\perp}} \colon K_c^\perp \to K_c^\perp$
is invertible, by the Implicit Function Theorem, (locally) around $t=0$ we have $w=w(t)$ with $w(0)=0$ and with
\[
\mathcal P_c \mathcal L_c(\rho_c+tw_c+w(t))=0.
\]
Let $\Phi(t)=\mathcal F_c(\rho_c+tw_c+w(t))$ be defined in a suitable neighborhood of $t=0$. 

We claim that 
\begin{equation}\label{claim1}
\emph{if $t=0$ is a local minimizer of $\Phi$, then $\rho_c$ is a local minimizer of $\mathcal F_c$}.
\end{equation} 
To see this, fix any $\rho$ with $\|\rho-\rho_c\|_{C^1}$ small. Then $\rho$ can be written in a unique way as 
\[
\rho=\rho_c+tw_c+w(t)+\xi, \quad \xi \in K_c^\perp.
\]
Notice that in this case we have, using \eqref{coerciva},
\[
\mathcal F_c''(\rho_c)(\xi,\xi)\ge M\|\xi\|_2^2, \quad \forall \xi \in K_c^\perp.
\]
As a consequence, if $|t|,\|\xi\|_2$ are sufficiently small, we get 
\[
\begin{aligned}
\mathcal F_c(\rho)&=\mathcal F_c(\rho_c+tw_c+w(t))+\mathcal F_c'(\rho_c+tw_c+w(t))(\xi)+\bigintsss_0^1(1-s)^2\mathcal F_c''(\rho_c+tw_c+w(t)+s\xi)(\xi,\xi)\,ds\\
&\ge \mathcal F_c(\rho_c+tw_c+w(t))+M\|\xi\|_2^2\\
&=\Phi(t)+M\|\xi\|_2^2.
\end{aligned}
\]
This means that if $|t|,\|\xi\|_2$ are sufficiently small, then $\mathcal F_c(\rho)\ge \Phi(t)+M\|\xi\|_2^2$. Therefore, if $t=0$ is a local minimizer of $\Phi$ we have 
\[
\mathcal F_c(\rho)\ge \Phi(0)+M\|\xi\|_2^2\ge \Phi(0)=\mathcal F_c(\rho_c)
\]
and thus $\rho_c$ is a local minimizer of $\mathcal F_c$, which proves \eqref{claim1}. 

We now want to relate $\Phi$ with $G$. We claim that there exist two  smooth functions $m=m(t),E=E(t)$ defined around $t=0$ with $m(0)>0$, $E(0)=E_c$, $E'(0)=1$ such that for $|t|$ sufficiently small it holds 
\begin{equation}\label{claim2}
\Phi'(t)=m(t)G(E(t)).
\end{equation}
For $E\in \R$ we let $R(E)=\rho_E(h)$ and let $\chi \colon [-h,h]\to\R$ be smooth and  such that $\chi(\pm h)=1$. We let 
\begin{equation}\label{claim2a}
v(E)=\rho(E)+(r-R(E))\chi
\end{equation}
where $\rho(E)(x)=\rho(x,c,E)$. Notice that $\rho(E_c)=\rho_c$. By construction, $v(E) \in X_r$. Let us decompose $v(E)-\rho_c$ as 
\[
v(E)-\rho_c=t(E)w_c+\omega(E), \quad \omega(E) \in K_c^\perp.
\]
Since $G(E)=R(E)^2-r^2$, by differentiation we get $G'(E)=2R'(E)R(E)$, from which $R'(E_c)=0$ since $G'(E_c)=0$ by assumption. Differentiating \eqref{claim2a} with respect to $E$ and evaluating in $E_c$ we obtain, using also \eqref{wc}, 
\[
w_c=t'(E_c)w_c+\omega'(E_c)
\]
from which $\omega'(E_c)=0$ and $t'(E_c)=1$. Moreover, $t(E_c)=\omega(E_c)=0$. In particular, $t$ is locally invertible around $t=0$, and hence $E=E(t)$, $E(0)=E_c$ and $E'(0)=1$. We obtain 
\[
\mathcal L_c(v(E))=(r-R(E))\bigintsss_0^1\mathcal L_c'(\rho(E)+s(r-R(E))\chi)(\chi)\,ds.
\]
Let 
\[
a(E)=-\frac{1}{R(E)+r}\bigintsss_0^1\mathcal L_c'(\rho(E)+s(r-R(E))\chi)(\chi)\,ds
\]
and let us now consider the equation given by 
\[
\mathcal P_ca(E)+\bigintsss_0^1\mathcal P_c\mathcal L'_c(v(E)+sG(E)b)(b)\,ds=0.
\]
Since $G(E_c)=0$, for $E=E_c$ the equation above reduces to 
\[
\mathcal P_ca(E_c)+\mathcal P_c\mathcal J_c(b)=0
\]
which has a solution $b=b(E_c)$ since $\mathcal P_c\mathcal J_c$ is invertible. By the Implicit function Theorem we can write $b=b(E)$ around $E_c$. Notice that $b(E)\in K_c^\perp$ by construction. Let 
\[
u(t)=v(E(t))+G(E(t))b(E(t))
\]
which is well defined around $t=0$. By construction we have $\mathcal P_c\mathcal L_c(u)=0$. By uniqueness of the implicit function, it must be 
\[
u(t)=\rho_c+tw_c+w(t)
\]
in a sufficiently small neighborhood of $t=0$. We deduce that 
\[
\begin{aligned}
\Phi'(t)&=\langle\mathcal L_c(\rho_c+tw_c+w(t)),w_c\rangle_{L^2}\\
&=\langle\mathcal L_c(u(t)),w_c\rangle_{L^2}\\
&=\langle\mathcal L_c(v(E(t))+G(E(t))b(E(t))),w_c\rangle_{L^2}\\
&=\langle\mathcal L_c(v(E(t)),w_c\rangle_{L^2}+G(E(t))\bigintsss_0^1\langle \mathcal L_c'(v(E(t))+sG(E(t))b(E(t))(b(E(t)),w_c\rangle\,ds\\
&=G(E(t))\langle a(E(t)),w_c\rangle_{L^2}+G(E(t))\bigintsss_0^1\langle \mathcal L_c'(v(E(t))+sG(E(t))b(E(t))(b(E(t)),w_c\rangle\,ds\\
&=m(t)G(E(t))
\end{aligned}
\]
where 
\[
m(t)=\langle a(E(t)),w_c\rangle_{L^2}+\bigintsss_0^1\langle \mathcal L_c'(v(E(t))+sG(E(t))b(E(t))(b(E(t)),w_c\rangle\,ds.
\]
Using the fact that $\mathcal J_c$ is self-adjoint and that $\mathcal J_c(w_c)=0$ we get $\langle\mathcal J_c(b(E_c)),w_c\rangle_{L^2}=\langle b(E_c),\mathcal J_c(w_c)\rangle_{L^2}=0$. Then 
\[
m(0)=-\frac{\langle\mathcal J_c(\chi),w_c\rangle_{L^2}}{2r}+\langle \mathcal J_c(b(E_c)),w_c\rangle_{L^2}=-\frac{\langle\mathcal J_c(\chi),w_c\rangle_{L^2}}{2r}.
\]
By a computation, we get
\[
\langle\mathcal J_c(\chi),w_c\rangle_{L^2}=2P_{\rho_c}(h)w_c'(h).
\]
Since $w_c(0)>0$ and we do not have any points in $(-h,h)$ conjugate to $-h$ we deduce that $w_c(x)>0$ for any $x\in (-h,h)$. This implies that $w_c'(h)<0$, because $w_c'(h)=0$ would give $w_c=0$. As a consequence, 
\[
m(0)=-\frac{\langle\mathcal J_c(\chi),w_c\rangle_{L^2}}{2r}>0
\]
and this ends the proof of the claim \eqref{claim2}. 

Now, since $G(E_c)=G'(E_c)=G''(E_c)=0$ we can easily have also $\Phi''(0)=\Phi'''(0)=0$. Since 
\[
\Phi^{iv}(0)=m(0)G'''(E_c)(E'(0))^3
\]
if $G'''(E_c)>0$ we obtain $\Phi^{iv}(0)>0$, because $m(0)>0$ and $E'(0)=1$. This means that $t=0$ is a local minimizer for $\Phi$. Collecting all the previous information, we can say that: 
\begin{itemize}
    \item[(c)] If $G'(E_c)=G''(E_c)=0$ and $G'''(E_c)> 0$ then $\rho_c$ is a local minimizer of $\mathcal F_c$.
\end{itemize}

\null
\noindent
{\sl Step 3: General discussion on the zeros of $G$.}
Remember that a zero $E^\ast$ of $G$ is called {\it simple} if $G'(E^\ast)\neq 0$, and it is called {\it non-simple} if $G'(E^\ast)=0$. 
For $0<c<r^2$ we have that
\[
\lim_{E\to 2\sqrt c}G(E)=c-r^2<0
\]
and 
\[
\lim_{E\to r+\sfrac{c}{r}}G(E)
=\frac{r^2-\frac{c^2}{r^2}}{2}\left(\cosh\frac{2h}{E}-1\right)>0.
\]
There exists at least a zero $E^\ast$ of $G$. 
We give a general discussion to better clarify what could happen. Let us denote with $E^*_{\max}$ the zero of $G$ with the highest value, namely the value of $E$ corresponding to the unique global minimizer of $\mathcal F_c$ when $\sfrac{h}{r}$ is small enough. If we assume that $E^*_{\max}$ is a simple zero, since there are no other zeros bigger than $E^*_{\max}$ it must be $G'(E^*_{\max})>0$ since the limits of $G$ at the boundary of its domain. Then, from the previous analysis the corresponding extremal of $\mathcal F_c$ is a local minimizer. This argument is actually more powerful. Indeed, we are able also to understand, in some situations, the nature of the other extremals of $\mathcal{F}_c$. For instance, if all the zeros of $G$ are simple, then the sign of $G'$ in the zeros of $G$ alternates. Since in our problem we know  that we have at most three zeros, denoted by  $E^*_1$, $E^*_2$ and $E_{\max}$, in the case of three simple zeros it must be
$$
G'(E^*_1)>0,\quad G'(E^*_2)<0,\quad G'(E^*_{\max})>0.
$$
In particular, $E^*_1$ corresponds to a local minimizer, while $E^*_2$ corresponds to an extremal which is not a local minimizer. 

\null
\noindent
{\sl Step 4: Analysis of the zeros of $G$.} Let us now determine the non-simple zeros of $G$, namely the values of $E$ for which $G(E)=G'(E)=0$, depending on the parameters $\sfrac{h}{r}$ and $c$. This means solving the system, for $c\in (0,r^2)$,
$$
\begin{cases}
    \dfrac{1}{2} E \sqrt{E^2-4 c} \cosh \dfrac{2 h}{E}-c+\dfrac{E^2}{2}=r^2\\
    E-\dfrac{h \sqrt{E^2-4 c} \sinh \dfrac{2 h}{E}}{E}+\dfrac{\left(E^2-2 c\right) \cosh \dfrac{2 h}{E}}{\sqrt{E^2-4 c}}=0.
\end{cases}
$$
We proceed, as done in \cite{bevilacqua2026existence}, by using the new dimensionless variables: $$
e=\frac{E}{r},\quad \gamma=\frac{c}{r^2},\quad \lambda=\frac{h}{r}.
$$
Then we have
$$
G(e)=\frac{e}{2}\sqrt{e^2-4\gamma}\cosh\frac{2\lambda}{e}
-\gamma+\frac{e^2}{2}-1
$$
and
$$
G'(e)=
e-\frac{\lambda\sqrt{e^2-4\gamma}}{e}\sinh\!\frac{2\lambda}{e}
+\frac{e^2-2\gamma}{\sqrt{e^2-4\gamma}}
\cosh\frac{2\lambda}{e}.
$$
From $G(e)=0$, we set
\begin{equation}\label{G0}
\cosh\frac{2\lambda}{e}=\left(\gamma+1-\frac{e^2}{2}\right)\frac{2}{e\sqrt{e^2-4\gamma}}
\end{equation}
and thus
$$\sinh\frac{2\lambda}{e}=\sqrt{\left(\gamma+1-\frac{e^2}{2}\right)^2\frac{4}{e^2 (e^2-4\gamma)}-1}=
\frac{2}{e}\sqrt{\frac{(\gamma+1)^2-e^2}{e^2-4\gamma}}.
$$
Substituting into $G'(e)$ yields 
$$
\begin{aligned}
G'(e)&=e-\frac{2\lambda}{e^2}\sqrt{(\gamma+1)^2-e^2}+\frac{2(e^2-2\gamma)}{e(e^2-4\gamma)}\left(\gamma+1-\frac{e^2}{2}\right)\\
&=\frac{2\left(
e\bigl(e^2-2\gamma(\gamma+1)\bigr)
-\lambda(e^2-4\gamma)\sqrt{(\gamma+1)^2-e^2}
\right)}
{e^2(e^2-4\gamma)}
\end{aligned}
$$
and the system can be rewritten as 
 \begin{empheq}[left={\empheqlbrace}]{align}
&\lambda=\frac{e(e^2-2\gamma(\gamma+1))}
{(e^2-4\gamma)\sqrt{(\gamma+1)^2-e^2}}
\label{eq:nonsimpleeq2}\\
&\frac{2(e^2-2\gamma(\gamma+1))}
{(e^2-4\gamma)\sqrt{(\gamma+1)^2-e^2}}=\operatorname{arccosh}\frac{2(\gamma+1)-e^2}{e\sqrt{e^2-4\gamma}}
\label{eq:nonsimpleeq1}
  \end{empheq}
and the solutions $e^*$ satisfy $G(e^*)=G'(e^*)=0$ and then they are  non-simple zeros of $G$. Since $\gamma\in (0,1)$, we know that $e\in (2\sqrt{\gamma},1+\gamma)$, and we compute the values of the functions
$$
f(e):=\frac{2(e^2-2\gamma(\gamma+1))}
{(e^2-4\gamma)\sqrt{(\gamma+1)^2-e^2}},\quad g(e):=\operatorname{arccosh}\frac{2(\gamma+1)-e^2}{e\sqrt{e^2-4\gamma}}
$$
at the boundary values of $e$. When $e\to 2\sqrt{\gamma}$ or $e\to 1+\gamma$, $f(e)\to +\infty$, while when $e\to 2\sqrt{\gamma}$, $g(e)\to +\infty$ and  when $e\to 1+\gamma$, $g(e)\to 0$.
Moreover, when $e\to 2\sqrt{\gamma}$, 
$
f(e)-g(e)\to +\infty
$, since denoting $\delta=e^2-4\gamma\to 0$, $$f(e)\sim \frac{4\gamma}{\delta},\quad g(e)\sim \log\frac{1-\gamma}{\sqrt{\gamma\delta}}=\log \frac{1-\gamma}{\sqrt{\gamma}}-\frac{1}{2}\log \delta.
$$
We now need to study the derivatives of $f$ and $g$. We have
$$
f'(e)=
\frac{2e\left[
e^4-2\gamma(3\gamma+1)e^2
+4\gamma(\gamma+1)(\gamma^2+2\gamma-1)
\right]}
{(e^2-4\gamma)^2\bigl((\gamma+1)^2-e^2\bigr)^{\sfrac{3}{2}}},\quad 
g'(e)=
-\frac{2\bigl(e^2-2\gamma(\gamma+1)\bigr)}
{e(e^2-4\gamma)\sqrt{(\gamma+1)^2-e^2}}.
$$
We study the sign of these expressions. We have 
$
g'(e)<0$ iff $ e^2>2\gamma(1+\gamma)
$. We notice that $e>2\sqrt{\gamma}$, so $e^2>4\gamma$ and $4\gamma>2\gamma(\gamma+1)$ when $\gamma\in (0,1)$. Thus $g'(e)<0$ for every $\gamma$ and then $g$ is strictly decreasing. 

\begin{figure}[htbp]
\begin{subfigure}{.33\linewidth}
	\centering
 		\includegraphics[width=0.95\textwidth]{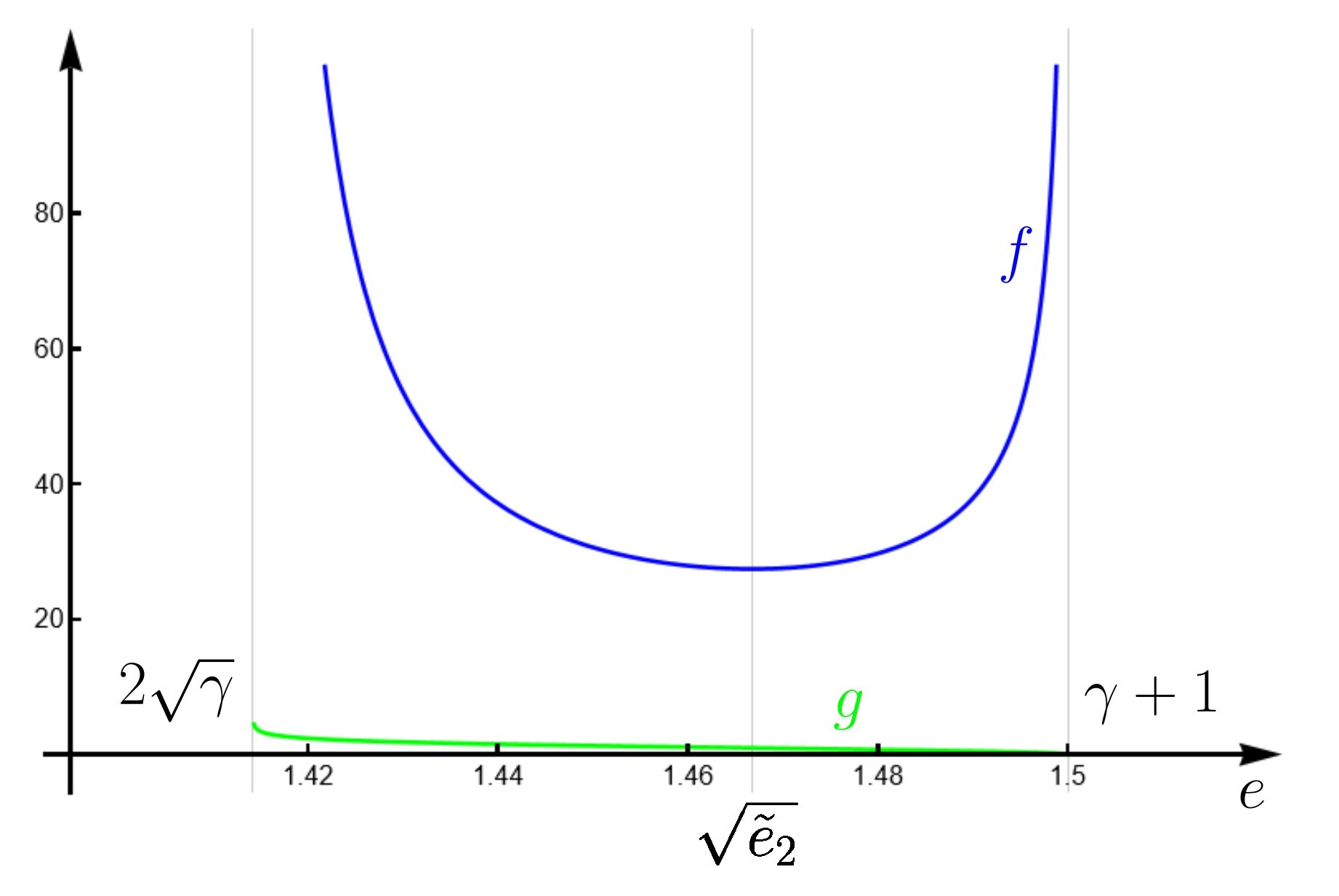}
        \caption{$\gamma=0.5>\gamma^*$}
\label{fig:gammagrande}
\end{subfigure}%
\begin{subfigure}{.33\linewidth}
	\centering
 		\includegraphics[width=0.95\textwidth]{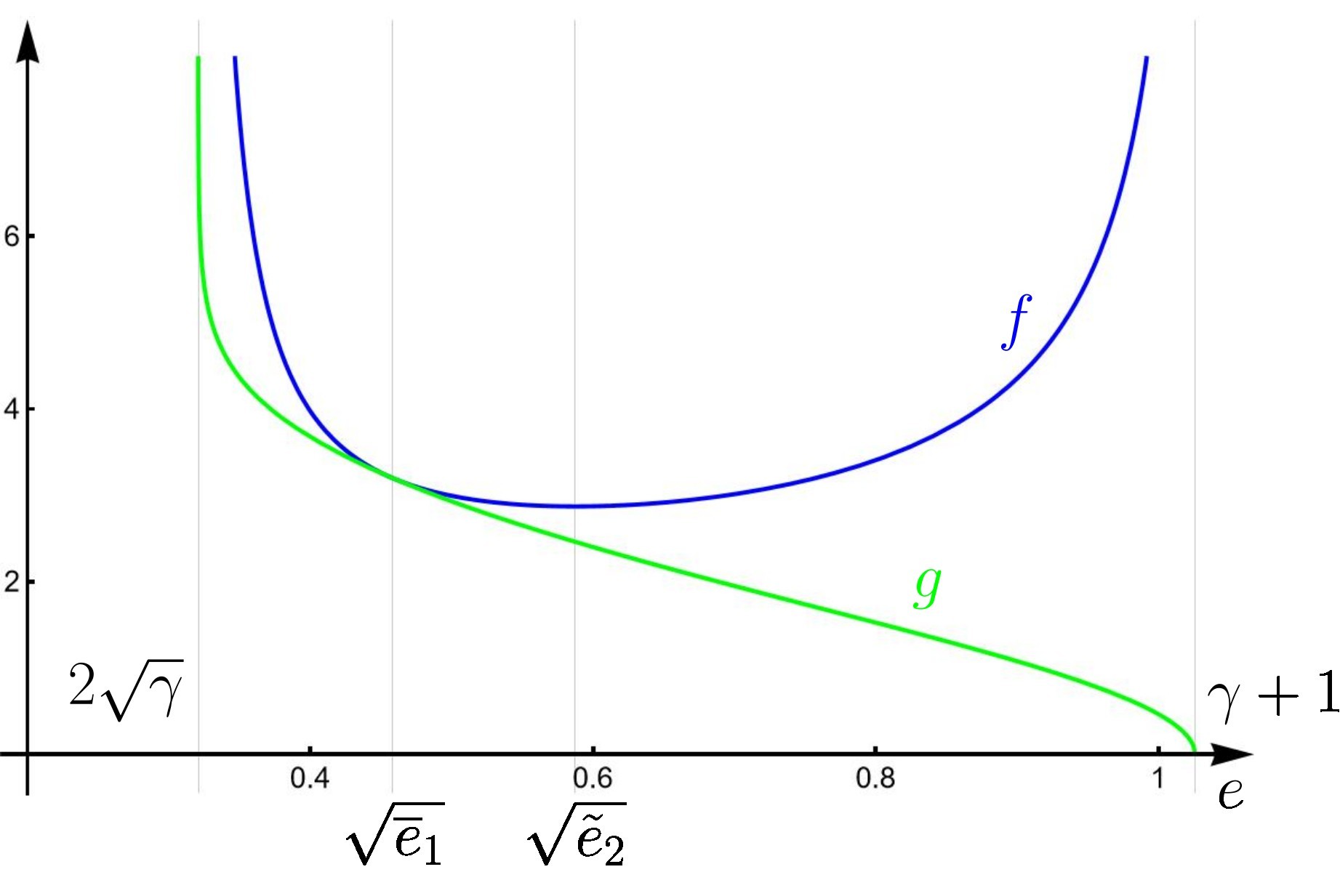}
        \caption{$\gamma=\gamma^*$}
\label{fig:gammastar}
\end{subfigure}
\begin{subfigure}{.33\linewidth}
	\centering
 		\includegraphics[width=0.95\textwidth]{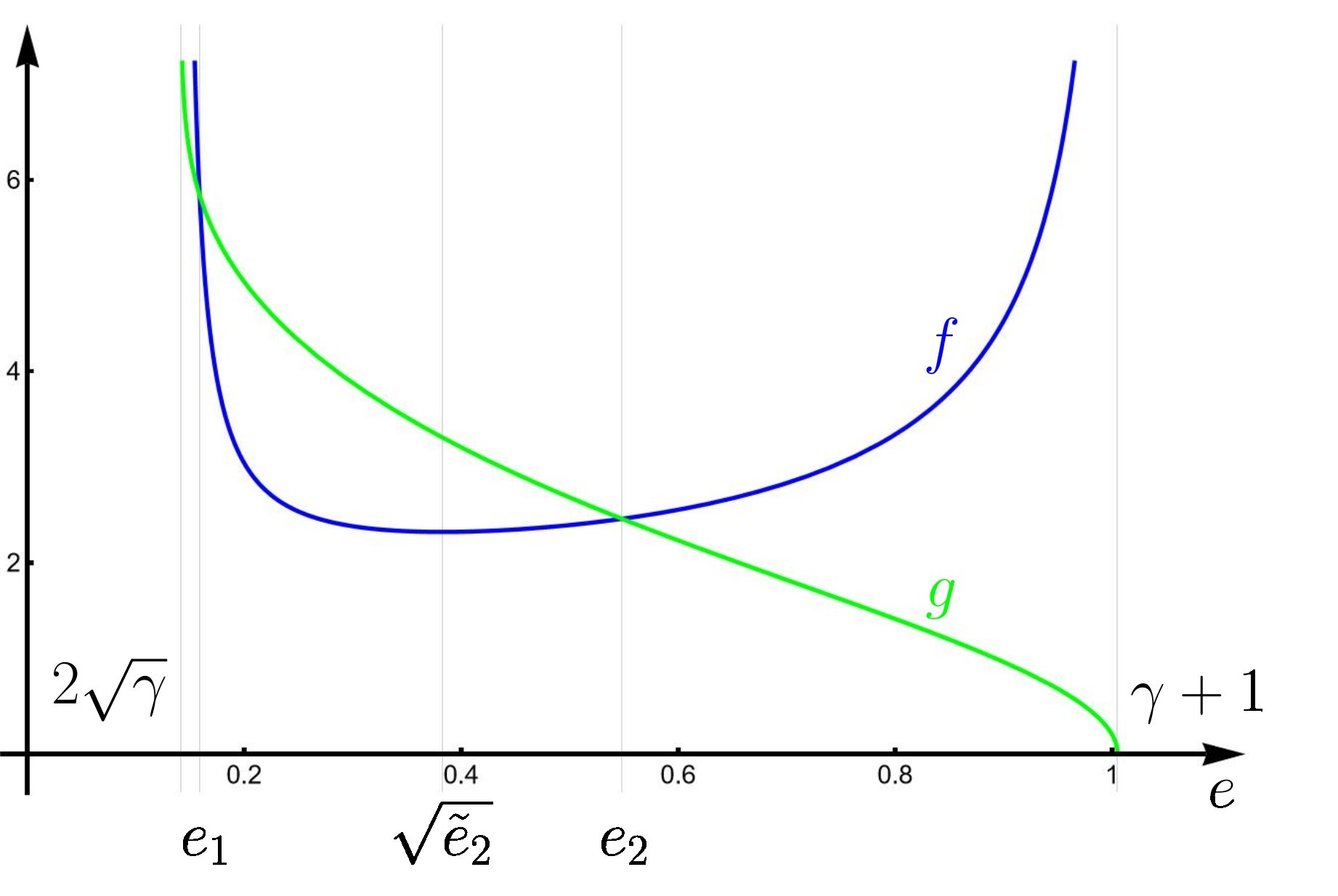}
\caption{$\gamma=0.005<\gamma^*$}
\label{fig:gammapiccolo}
\end{subfigure}
\caption{The functions $f$ and $g$ have zero, one or two points of intersection depending on the value of $\gamma$, if respectively $\gamma>\gamma^*$, $\gamma=\gamma^*$ and $\gamma<\gamma^*$. If they have one intersection point, we denote it by $\sqrt{\overline{e}_1}$. If they have two intersection points, we denote them by $e_1$ and $e_2$. $\sqrt{\Tilde{e}_2}$ is the abscissa of the minimum point of $f$.}
\label{fig:feg}
\end{figure}

On the other side, $f'(e)\ge0$ when
$$
e^4-2\gamma(3\gamma+1)e^2
+4\gamma(\gamma+1)(\gamma^2+2\gamma-1)\ge 0
$$
which gives
$$
e^2\le \gamma(3\gamma+1)
-(1-\gamma)\sqrt{\gamma(5\gamma+4)}=:\Tilde{e}_1 \vee e^2\ge  \gamma(3\gamma+1)
+(1-\gamma)\sqrt{\gamma(5\gamma+4)}=:\Tilde{e}_2.
$$
We have to determine if these values are acceptable.
We know that $4\gamma<e^2<(\gamma+1)^2$, and we notice that 
$$
4\gamma>\Tilde{e}_1,\quad \text{since}\quad 4\gamma>3\gamma^2+\gamma-(1-\gamma)\sqrt{\gamma(5\gamma+4)} \quad \text{implies}\quad 3\gamma(1-\gamma)>-(1-\gamma)\sqrt{\gamma(5\gamma+4)}
$$
and the l.h.s. is strictly positive while the r.h.s. is strictly negative. Thus, $\Tilde{e}_1$ does not lie in the interval of $e$ we are considering.
On the other side,
$$
4\gamma<\Tilde{e}_2 \quad \text{since}\quad 3\gamma(1-\gamma)<(1-\gamma)\sqrt{\gamma(5\gamma+4)}\quad \text{implies}\quad \gamma(\gamma-1)^3<0
$$
that is verified since $\gamma<1$. Moreover
$$
(\gamma+1)^2>\Tilde{e}_2 \quad \text{since}\quad -2\gamma^2+\gamma+1>(1-\gamma)\sqrt{\gamma(5\gamma+4)}
\quad \text{implies}\quad \begin{cases}
    -2\gamma^2+\gamma+1>0\\
    -(1+\gamma)(\gamma-1)^3>0
\end{cases} 
$$
that are both true in the regime $\gamma\in(0,1)$. Thus $f'(e)>0$ iff $e^2> \Tilde{e}_2$, namely $e>\sqrt{\Tilde{e}_2}$, since the other zero is negative and we know $e>0$. Then $f(e)$ strictly decreases for $e\in(2\sqrt{\gamma},\sqrt{\Tilde{e}_2})$, has a minimum in $\sqrt{\Tilde{e}_2}$ and strictly increases for $e\in (\sqrt{\Tilde{e}_2},\gamma+1)$.
Thus, we have just the following possibilities  depending on the value of $\gamma\in (0,1)$ (see also \Cref{fig:feg}):
\begin{itemize}
    \item $f$ and $g$ have two points of intersection;
    \item $f$ and $g$ have one point of intersection $\overline{e}$, and in that point $f'(\overline{e})=g'(\overline{e})$;
    \item $f$ and $g$ do not intersect.
\end{itemize}
We thus study the value of $\gamma$ for which $f'(\overline{e})=g'(\overline{e})$ and the value of $\overline{e}$. This happens when
$$
e^2\left[
e^4-2\gamma(3\gamma+1)e^2
+4\gamma(\gamma+1)(\gamma^2+2\gamma-1)
\right]=
-\bigl(e^2-2\gamma(\gamma+1)\bigr)(e^2-4\gamma)\bigl((\gamma+1)^2-e^2\bigr)
$$
which gives
$$
e^4 (1-3 (\gamma-2) \gamma)+2 e^2 (\gamma-5) \gamma(\gamma+1)^2+8 \gamma^2 (\gamma+1)^3=0
$$
i.e.
$$
e^2=\frac{(\gamma-5) \gamma (\gamma+1)^2-(1-\gamma) \gamma (\gamma+1)\sqrt{ (\gamma+1) (\gamma+17)}}{3 (\gamma-2) \gamma-1}=:\overline{e}_1,
$$
$$e^2=\frac{(\gamma-5) \gamma (\gamma+1)^2+(1-\gamma) \gamma (\gamma+1)\sqrt{ (\gamma+1) (\gamma+17)}}{3 (\gamma-2) \gamma-1}=:\overline{e}_2,
$$
where by standard computations, the denominator is negative for $\gamma\in (0,1)$.
Analogously to what was done before, we have to check if these solutions are in the domain of $G$. We have $\overline{e}_2<4\gamma$, indeed
$$
4 \gamma (3 (\gamma-2) \gamma-1)-(\gamma-5) \gamma (\gamma+1)^2<(1-\gamma) \gamma (\gamma+1) \sqrt{(\gamma+1) (\gamma+17)}
$$
that gives 
$$
(\gamma-14) \gamma+1<(\gamma+1) \sqrt{(\gamma+1) (\gamma+17)},\quad \text{i.e.}\quad \begin{cases}
    (\gamma-14) \gamma+1\ge 0\\
    \gamma (-5 - 3 (-3 + \gamma) \gamma) < 1
\end{cases}\cup (\gamma-14) \gamma+1< 0,
$$
satisfied by every $\gamma\in(0,1)$. Thus, $\overline{e}_2$ does not lie in the interval of $e$ we are considering.
As for $\overline{e}_1$, in the first place we have $\overline{e}_1>4\gamma$ since this reduces to
$$
(\gamma-14) \gamma+(\gamma+1) \sqrt{(\gamma+1) (\gamma+17)}+1>0
$$
that is satisfied by every $\gamma\in(0,1)$. Moreover, $\overline{e}_1<(\gamma+1)^2$, as this is equivalent to 
$$
(\gamma+1) (2 \gamma+1)>\gamma \sqrt{(\gamma+1) (\gamma+17)}
$$
that is true for $\gamma\in(0,1)$.
Then $\overline{e}_1$ is acceptable and thus $\sqrt{\overline{e}_1}$ describes the abscissa such that $f'(\sqrt{\overline{e}_1})=g'(\sqrt{\overline{e}_1})$ depending on the value of $\gamma$.
However, to have $f(\sqrt{\overline{e}_1})$ tangent to $g(\sqrt{\overline{e}_1})$, we also need $f(\sqrt{\overline{e}_1})=g(\sqrt{\overline{e}_1})$, and so
$$
\frac{2(\overline{e}_1^2-2\gamma(\gamma+1))}
{(\overline{e}_1^2-4\gamma)\sqrt{(\gamma+1)^2-\overline{e}_1^2}}=\operatorname{arccosh}\frac{2(\gamma+1)-\overline{e}_1^2}{\sqrt{\overline{e}_1}\sqrt{\overline{e}_1^2-4\gamma}}.
$$
Substituting the expression of $\overline{e}_1$, we obtain an equation in $\gamma$, whose zero can only be found through Mathematica and is precisely 
$\gamma=\gamma^*\sim 0.0257$ (for which $\sqrt{\overline{e}_1}\sim 0.458$), see for comparison the orange curve in Figure 5.3 in \cite{bevilacqua2026existence} that is obtained for $\gamma=\gamma^*$ and presents an inflection point for $e=\sqrt{\overline{e}_1}$.

\begin{figure}[htbp]
    \centering
    \includegraphics[width=0.5\linewidth]{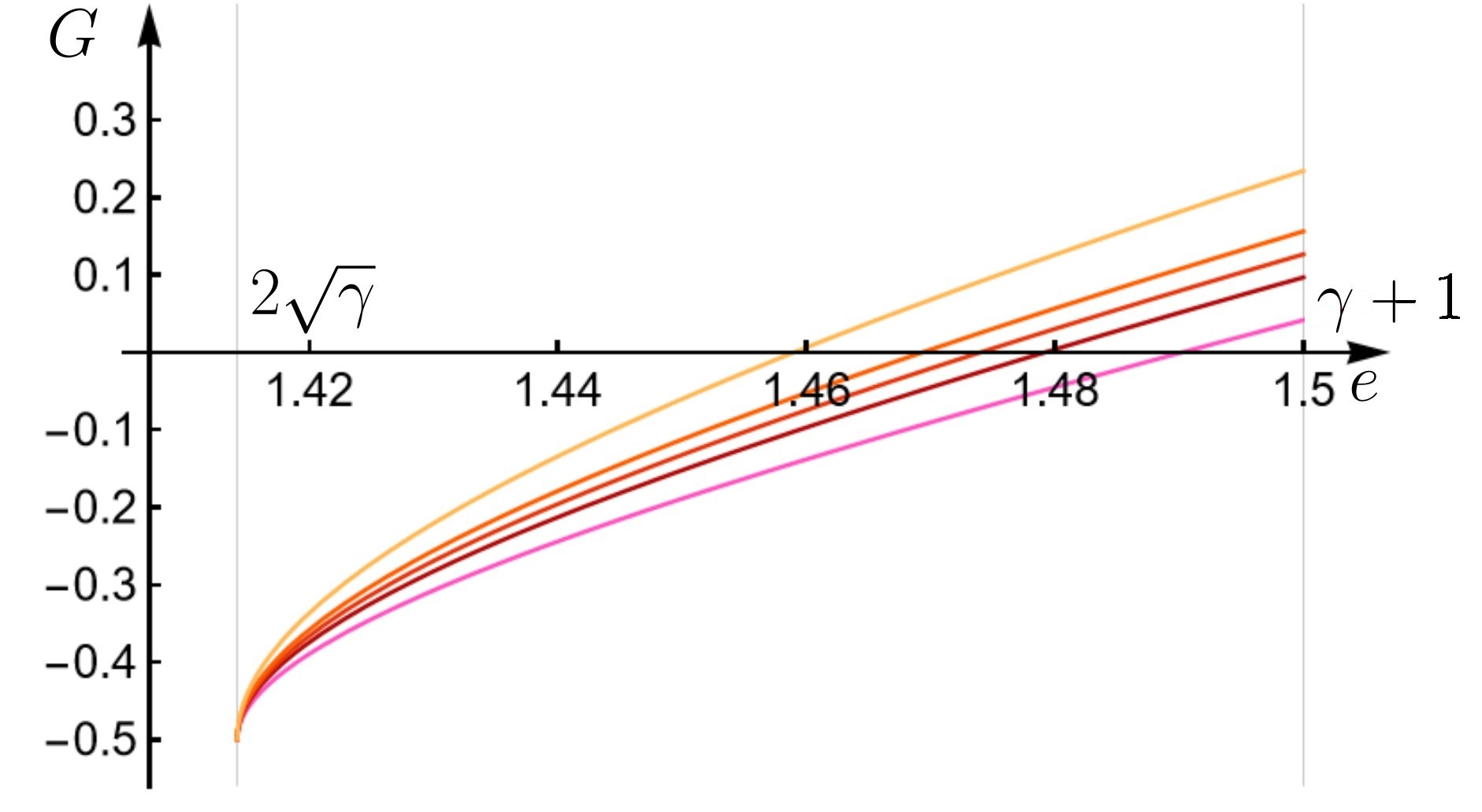}
    \caption{The function $G$ for $\gamma=0.5>\gamma^*$ and for different values of $\lambda$: from the bottom to the top, $\lambda=0.35, \omega, 0.6, \sfrac{1}{m}, 0.8$.  In any case, also for values of $\lambda$ greater than $\omega$ or $\sfrac{1}{m}$, we have a unique simple zero $e^*_{\max}$ corresponding to a local minimizer, with $G'(e^*_{\max})>0$, since $G$ is strictly increasing.}
    \label{fig:cgrande}
\end{figure}

Thus, if $\gamma=\gamma^*$, we have $f\ne g$ apart from $e=\sqrt{\overline{e}_1}$, and in particular it $f>g$ apart from $e=\sqrt{\overline{e}_1}$, so there is a unique intersection, see \Cref{fig:gammastar}. If $\gamma>\gamma^*$, $f>g$ on the whole interval $(2\sqrt{\gamma},\gamma+1)$, and thus there are no intersections, see \Cref{fig:gammagrande}. Otherwise, if $\gamma\in(0,\gamma^*)$, $f$ and $g$ have two intersection points $e_1$ and $e_2$, where we choose $e_1<e_2$ and $f>g$ for $e<e_1$ and $e>e_2$, see \Cref{fig:gammapiccolo}.\\
\\
\textbf{Case 1.} If $\gamma>\gamma^*$, then $G'(e)\neq 0$ for every $e$ since there are no intersection points between $f$ and $g$, so $G$ has no stationary points and is strictly increasing since $f>g$: in its unique zero $e^*_{\max}$, $G'(e^*_{\max})>0$, and thus these value corresponds to a local minimizer of $\mathcal{F}_c$ since Step 2 - (b). This completes the proof of (b) in \Cref{main} with $c>c^\ast$. In \Cref{fig:cgrande} we plot the function $G$ for $\gamma=0.5>\gamma^*$ and for different values of $\lambda=\sfrac{h}{r}$, showing the behavior of $G$ that we just proved.
\\
\\
\textbf{Case 2.} If $\gamma=\gamma^\ast$, it holds $G'(\sqrt{\overline{e}_1})=0$ with $\sqrt{\overline{e}_1}\sim 0.458$. Using \eqref{G0},  $G(\sqrt{\overline{e}_1})=0$ becomes 
$$
\cosh\frac{2\lambda}{\sqrt{\overline{e}_1}}=\left(\gamma^*+1-\frac{\overline{e}_1}{2}\right)\frac{2}{\sqrt{\overline{e}_1}\sqrt{\overline{e}_1-4\gamma^*}},
$$
which has a unique solution $\lambda^\ast$; it turns out that 
\[
\lambda^\ast\sim 0.733053, \quad \lambda^*>\frac{1}{m}.
\]
(see again Figure 5.3 in \cite{bevilacqua2026existence}, $\lambda^*$ is the height of the inflection point of the orange curve obtained for $\gamma=\gamma^*$). For the couple of parameters $(\gamma^*,\lambda^*)$ we have a non-simple zero of $G$. A direct computation shows that 
\[
G''(\sqrt{\overline{e}_1})=0, \quad G'''(\sqrt{\overline{e}_1})>0.
\]
We are in position to apply Step 2 - (c) and therefore the corresponding extremal is a local minimizer of $\mathcal F_c$. This proves \Cref{main} - (b) with $c=c^\ast$ and $\sfrac{h}{r}=\lambda^\ast$. 
If $\lambda\ne \lambda^\ast$ then $G(\sqrt{\overline{e}_1})\ne 0$ and this means that the unique zero $e^\ast_{\max}$ of $G$ is simple with $G'(e^\ast_{\max})>0$, hence by Step 2 - (b) the corresponding extremal is a local minimizer. This ends the proof of \Cref{main} - (b) when $c=c^\ast$.
\begin{figure}[htbp]
    \centering
    \includegraphics[width=0.5\linewidth]{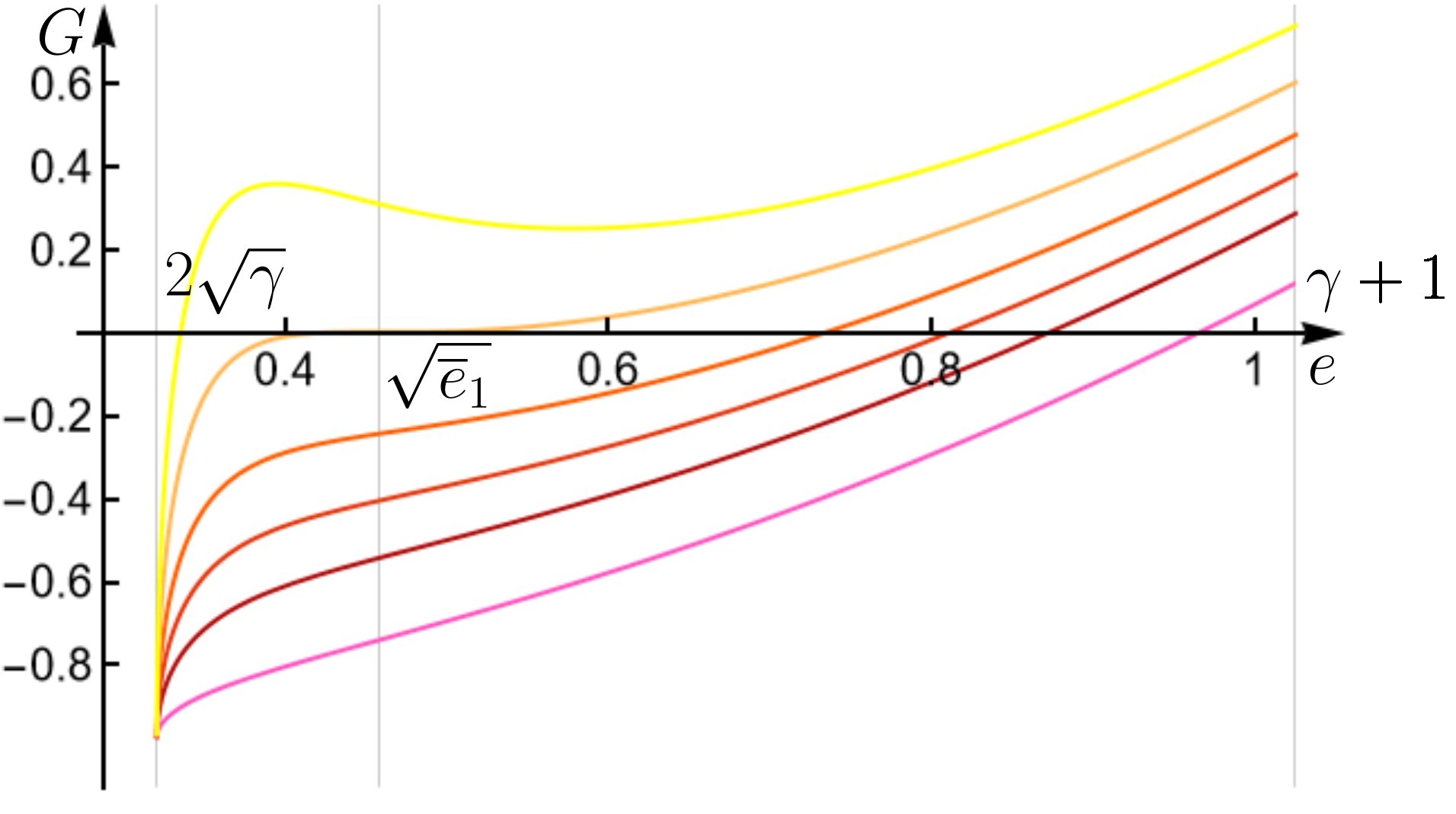}
    \caption{The function $G$ for $\gamma=\gamma^*$ and for different values of $\lambda$: from the bottom to the top, $\lambda=0.35, \omega, 0.6, \sfrac{1}{m}, \lambda^*, 0.8$. For $\lambda\neq \lambda^*$, also greater than $\omega$ or $\sfrac{1}{m}$,  we have a unique simple zero $e^*_{\max}$ corresponding to a local minimizer with $G'(e^*_{\max})>0$, since $G$ is strictly increasing. For $\lambda=\lambda^*$, we have a unique non-simple zero $\sqrt{\overline{e}_1}$, corresponding again to a local minimizer.}
    \label{fig:cstar}
\end{figure}

\null

\noindent
\textbf{Case 3.} If  $0<\gamma<\gamma^*$,  we have two values of $e$, $e_1$ and $e_2$, for which $G'(e_1)=G'(e_2)=0$. Moreover, $G'(e)>0$ for $e<e_1$ and $e>e_2$. We notice that by the study of the sign of $G'$, $G(e_1)$ is a local maximum and $G(e_2)$ a local minimum. 
We now have different possibilities:
\begin{itemize}
    \item  $e_1$ and  $e_2$ are not zeros: 
     this means that $G(e_1)\neq 0$ and $G(e_2)\neq 0$. We have now three possible situations (obviously, it must be $G(e_1)>G(e_2)$): \begin{enumerate}
        \item if $G(e_1)>0$ and $G(e_2)<0$, we have three simple zeros, denoted by $e^*_1$, $e^*_2$ and $e^*_{\max}$ with $e^*_1< e^*_2<e^*_{\max}$. We also have $e_1^*<e_1$, $e_1<e_2^*<e_2$ and $e_2<e^*_{\max}$. Being simple zeros, $e^*_1$ and $e^*_{\max}$  correspond to local minimizers since $G$ is strictly increasing there, while $e^*_2$ corresponds to an unstable extremal since $G'(e^*_2)<0$;
        \item if $G(e_1)<0$ and $G(e_2)<0$, we have a unique simple zero, denoted by $e^*_{\max}$ with $e^*_{\max}>e_2$, with $G'(e^*_{\max})>0$ and thus it corresponds to a local minimizer;
        \item if $G(e_1)>0$ and $G(e_2)>0$, we have again a unique simple zero $e^*_{\max}$, with $e^*_{\max}<e_1$. Then again $G'(e^*_{\max})>0$ there and it corresponds to a local minimizer;
    \end{enumerate}
    \item $G(e_1)=0$ or $G(e_2)=0$, i.e. $e_1$ is a non-simple zero or $e_2$ is a non-simple zero (both is impossible due to the fact that they are the unique stationary points, so have both of them non-simple zeros one would need an additional stationary point). Thus, from standard considerations on the derivative of $G$, the total number of zeros of $G$ is two. Then, we have two possibilities:
    \begin{enumerate}
        \item $G(e_1)=0$ and $G(e_2)<0$, then we have a non-simple zero in $e_1$ and a greater simple zero $e^*_{\max}>e_2$ that corresponds to a local minimizer since $G'(e^*_{\max})>0$. The two critical points that are not the minimizer intuitively collapse in one critical point corresponding to the non-simple zero, with $G'(e_1)=0$, i.e. $e_1=e_1^*=e_2^*$;
        \item  $G(e_2)=0$ and $G(e_1)>0$, then we have a lower  simple zero $e_1^*<e_1$ that corresponds to a local minimizer as $G'(e_1^*)>0$ and a greater non-simple zero in $e_2$, where the greatest two extremals intuitively collapse in an extremal  corresponding to $e_2=e_2^*=e^*_{\max}$. 
    \end{enumerate}
\end{itemize}

   We can finally obtain some information of $\lambda$, i.e. on the geometric aspect ratio of the problem, in view of possible insights on solutions to the problem in the regime $\sfrac{h}{r}>\omega$. From $G(e_1)=0$ or $G(e_2)=0$, we have equation \eqref{eq:nonsimpleeq2}, that gives
$$
\lambda_i=
\frac{e_i(e_i^2-2\gamma(\gamma+1))}
{(e_i^2-4\gamma)\sqrt{(\gamma+1)^2-e_i^2}},\quad \text{for $i=1$ or $i=2$}.
$$
Since the equality $f(e)=g(e)$ (equation \eqref{eq:nonsimpleeq1}) is precisely the one allowing to compute the stationary points of the colored curves in Figure 5.3 in \cite{bevilacqua2026existence} and that the equation  \eqref{eq:nonsimpleeq2} is an alternative formulation of the boundary conditions (i.e. of the equation of the colored curves in that figure), the non-simple zeros of $G$ correspond to the stationary points of those curves. 

\begin{figure}[htbp]
    \centering
    \includegraphics[width=0.5\linewidth]{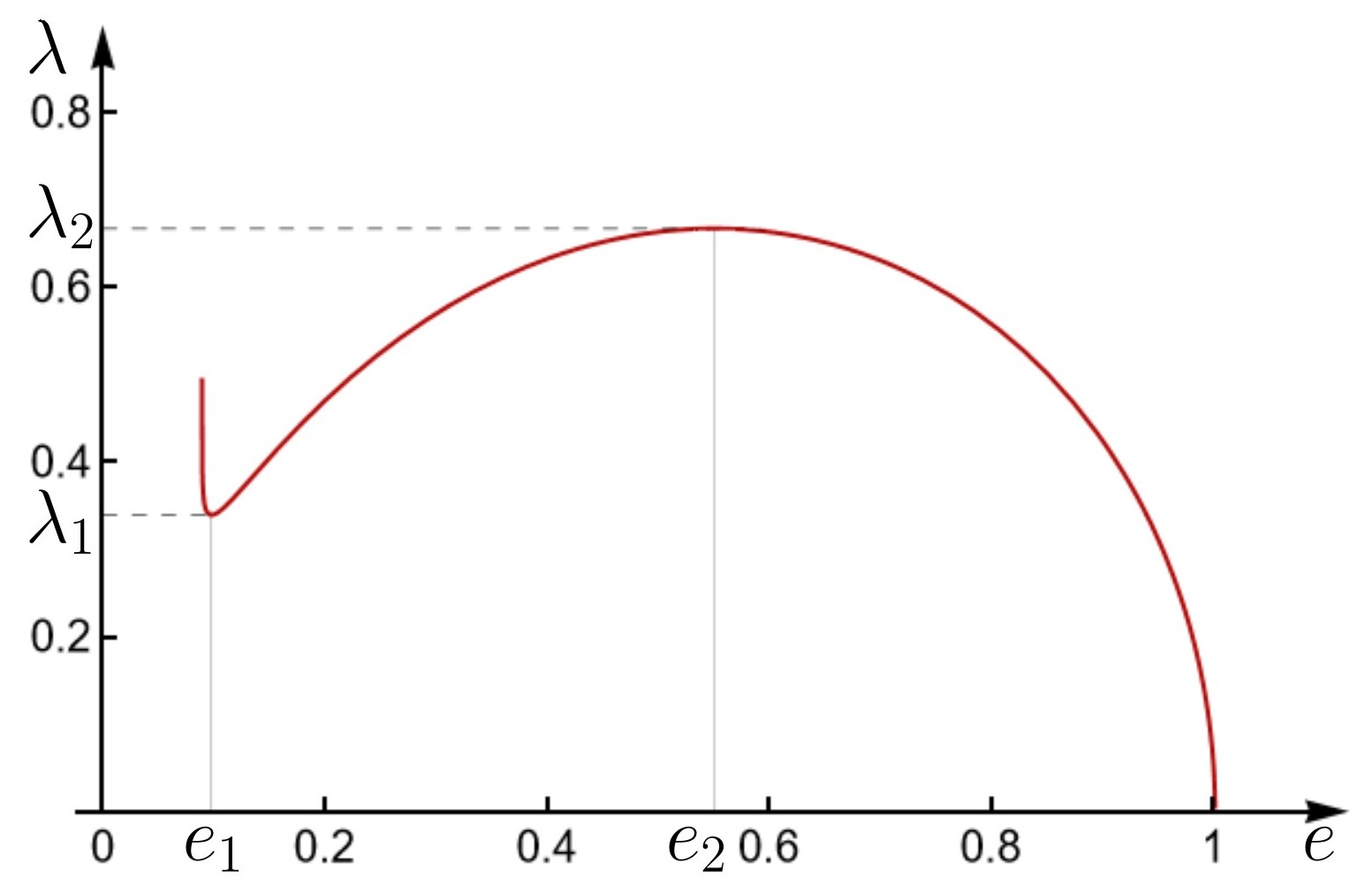}
    \caption{The red curve represents the function in equation \eqref{eq:oldwork} that writes the boundary condition $\rho_c=h$. The function is represented for $\gamma=0.002$. The figure shows that the non-simple zeros $e_1$ and $e_2$ of $G$, and their corresponding $\lambda_1$ and $\lambda_2$, correspond to the abscissa and heights of the stationary points of the function, where intuitively two extremals of the functional collapse in an extremal corresponding to the non-simple zero.}
    \label{fig:oldwork}
\end{figure}

As an example, we fix now a value of $\gamma$ to compare this result with Figure 5.3 in \cite{bevilacqua2026existence}, e.g. $\gamma=0.002$. From $G'(e)=0$, we obtain $e_1\sim 0.098$ and $e_2\sim 0.551$, and the corresponding values of $\sfrac{h}{r}$ are 
$\lambda_1\sim 0.339$ and $\lambda_2\sim 0.667$. These values are exactly the abscissas
and heights of the minimum and the maximum of the red curve in Figure 5.3  for the chosen $\gamma$. For the sake of clarity, in \Cref{fig:oldwork}, we represent exactly this red curve, with equation 
\begin{equation}
\label{eq:oldwork}
\lambda =\frac{e}{2}\operatorname{arccosh}\frac{2-e^2+2\gamma}{e\sqrt{e^2-4\gamma}}
\end{equation}
and with the stationary points of abscissas $e_1$ and $e_2$ and heights $\lambda_1$ and $\lambda_2$.

\null

\begin{figure}[htbp]
    \centering
    \includegraphics[width=0.7\linewidth]{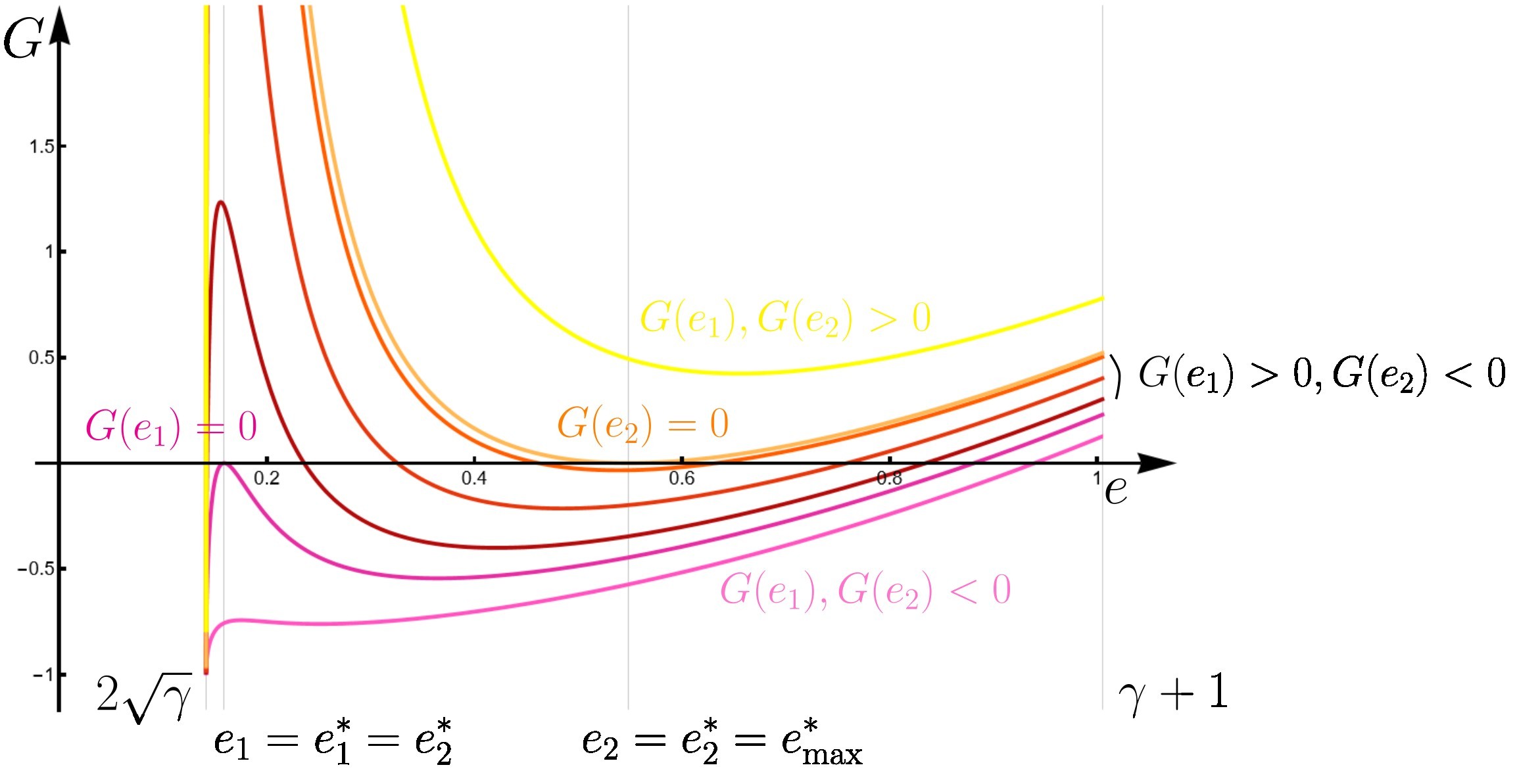}
    \caption{The function $G$ for $\gamma=0.005<\gamma^*$ and for different values of $\lambda$: from the bottom to the top, $\lambda=0.35, \lambda_1\sim 0.464, \omega, 0.6, \sfrac{1}{m}, \lambda_2\sim 0.674, 0.8$. The different values of $\lambda$ allow us to describe all the different possibilities that can happen and whose associated stability we discussed.}
    \label{fig:cpiccolo}
\end{figure}

We can finally relate the equation $G(e)=0$ with equation \eqref{eq:nonsimpleeq2}, which is its alternative form. We sum up here the results for $0<\gamma<\gamma^*$ depending on the value of $\lambda=\sfrac{h}{r}$. We remark that 
\[
\partial_\lambda G=\sqrt{e^2-4 \gamma } \sinh\frac{2 \lambda }{e}>0
\]
so that the function $G$ is strictly increasing in $\lambda$. The results are shown in \Cref{fig:cpiccolo}. They can also be obtained, in the specific case $\gamma=0.002$, by studying the intersection points between the red curve in \Cref{fig:oldwork}
and an horizontal line representing a value of $\lambda$, namely of $\sfrac{h}{r}$.

For every fixed $\overline{\gamma}$ in $(0,\gamma^*)$, the following characterization holds:
\begin{itemize}
    \item for $\sfrac{h}{r}<\lambda_1$, since $G$ is increasing in $\lambda$, $G(e_1)<0$ and $G(e_2)<G(e_1)<0$. Then, we have a unique  simple zero $e^*_{\max}$ higher than $e_2$ corresponding to a local minimizer;
    \item for $\sfrac{h}{r}=\lambda_1$, $G(e_1)=0$ and $G(e_2)<0$: we have a non-simple zero in $e_1=e_1^*=e_2^*$ and a greater simple zero $e^*_{\max}>e_2$ corresponding to a local minimizer;
    \item for $\lambda_1<\sfrac{h}{r}<\lambda_2$, since $G$ is increasing in $\lambda$, $G(e_1)>0$ and $G(e_2)<0$. Then, we have three simple zeros $e_1^*$, $e_2^*$ and $e^*_{\max}$, with $e_1^*<e_1$, $e_1<e_2^*<e_2$ and $e_2<e^*_{\max}$, respectively corresponding to a local minimizer, unstable extremal and a local minimizer;
    \item for $\sfrac{h}{r}=\lambda_2$, $G(e_2)=0$ and $G(e_1)>0$: we have a lower simple zero $e_1^*<e_1$ corresponding to a local minimizer and a non-simple zero in $e_2=e_2^*=e_{\max}$;
    \item for $\sfrac{h}{r}>\lambda_2$, since $G$ is increasing in $\lambda$,   $G(e_2)>0$ and $G(e_1)>G(e_2)>0$. Then, we have a unique simple zero $e_1^*$ lower than $e_1$ corresponding to a local minimizer.
\end{itemize}

This analysis completes the proof of \Cref{main}. In \Cref{fig:cpiccolo} we plot the function $G$ for $\gamma=0.005<\gamma^*$ and for different values of $\lambda=\sfrac{h}{r}$, showing the behavior of $G$ that we just explained.

\null

Moreover, taking into account also Figure 5.3 of \cite{bevilacqua2026existence}, we notice that:
   \begin{itemize}
   \item it holds  $\lambda_1<\lambda_2$ for all $\gamma$, since $G$ is strictly increasing in $\lambda$;
       \item $\lambda_2>\sfrac{1}{m}$ for all $\gamma>0$, since $\lambda_2$ is the maximum value of the colored curves in that Figure, and the lowest of the curves is the one in blue for the catenary, for which the maximum has value $\sfrac{1}{m}$. This is also confirmed by \Cref{fig:oldwork}, for $\gamma=0.002$.
   \end{itemize}
This discussion gives an insight on what happens for values of $\sfrac{h}{r}>\sfrac{1}{m}$. If $\sfrac{h}{r}=\lambda_2$, $e_1^*$ corresponds to a local minimizer and $e_2^*$ and $e_{\max}^*$ collapse in the non-simple zero $e_2$ with $G'(e_2)=0$. If $\sfrac{h}{r}\neq \lambda_2$, $e_1^*$ corresponds to a local minimizer. Thus, a solution would always exist for the problem even when $\sfrac{h}{r}>\sfrac{1}{m}$. When $\sfrac{h}{r} \in[\omega,\sfrac{1}{m}]$, one of the first three points can happen, but in every case one has at least a local minimizer, so a solution to the problem could exist for every $\sfrac{h}{r}\ge \omega$.
Finally, it can be noticed that, as $\lambda$ increases, the value of the zero corresponding to the local minimizer strictly decreases, the value of $e_2$ increases and the value of $e_1$ decreases.

\subsubsection{\texorpdfstring{$c=0$}{c}}

In the particular case $c=0$, it is known that we have two extremals  for $\mathcal{F}_0$,  where the one with the highest first integral $E$ is a local minimizer and the other is unstable. 
While the right limit at $E\to r+\sfrac{c}{r}=r$ can be again considered valid and is a positive quantity, the left limit carried out before at the boundary value $2\sqrt{c}$ of $E$ cannot be taken into account, since it presents the quantity 
\[
\cosh\frac{2h}{E}\sqrt{E^2-4c}
\]
with the first factor tending to $0$ as before, and the second to $+\infty$ since the denominator of the argument tends to vanish. By just substituting $c=0$, without carrying out the limit, it holds that the function $G$ has the expression 
$$
G(E)=E^2\cosh^2\frac{h}{E}-r^2$$
with $E=\rho_0(0)$, that with the usual change of notation reads
$$
G(e)=e^2\cosh^2\frac{\lambda}{e}-1
$$
Then $G$ tends to $+\infty$ for $e\to 0$ and  to $ \sinh^2 \lambda>0$ as $e\to 1$. 
Moreover, it is strictly decreasing for $e<\sfrac{\lambda}{t^*}$, has a minimum for $e=\sfrac{\lambda}{t^*}$ and is strictly increasing for $e>\sfrac{\lambda}{t^*}$, where $t^*$ is the solution of $t \tanh t=1$, $t^*\sim 1.19968$. 
Indeed, $G'(e)$ reads as
$$
2\cosh\frac{\lambda }{e}\left(e \cosh\frac{\lambda }{e}-\lambda  \sinh\frac{\lambda }{e}\right).
$$
Then, it vanishes if and only if
$$
\cosh\frac{\lambda}{e}
=
\frac{\lambda}{e}\sinh\frac{\lambda}{e}, \quad \text{i.e.}\quad \frac{\lambda}{e}\tanh \frac{\lambda}{e}=1 \quad \text{i.e.}\,\frac{\lambda}{e}=t^*.
$$
Then, if the value of the minimum is enough low, there exists two zeros of $G$, denoted by $e^*_1$ and $e^*_2$, $e^*_1<e^*_2$, that are the solutions of the transcendent equation  translating the boundary condition $r=E\cosh\sfrac{h}{E}$.
Thus, from the graphical study of $G$, if $\min G<0$, we have $G'(e^*_1)<0$ and thus it corresponds to an unstable extremal for $\mathcal{F}_0$, while $G'(e_2^*)>0$ and thus it corresponds to a local minimizer. The condition $\min G<0$ is equivalent to the well-known threshold $\sfrac{h}{r}<\sfrac{1}{m}\sim 0.6627$.
If $\min G=0$, then we have a unique zero $e^*$, that is non-simple since the graph of $G$ is tangent to the horizontal axis and is precisely the one obtained for $\sfrac{h}{r}=\sfrac{1}{m}$. It turns out that $G''(e^\ast)\ne 0$. Applying the procedure in Step 2, precisely \eqref{claim1}, we deduce that such an extremal is unstable.
The study of the non-simple zeros obviously confirms the study of the behaviour of the function $G$ just presented. The equation \eqref{eq:nonsimpleeq1} becomes 
$$
\frac{2 }{\sqrt{1-e^2}}=\operatorname{arccosh}\left(\frac{2}{e^2}-1\right),
$$
whose unique zero (found through Mathematica, v.15) is $e^*\sim 0.552434$, that is precisely the value of $e$ found in \cite{bevilacqua2026existence} corresponding to the point where the two branches of catenaries coalesce (i.e. $e_1^*$ and $e_2^*$ collapse in $e^*$): in this case we have a non-simple zero, since at that point  $\lambda=\lambda^*=\sfrac{1}{m} \sim 0.663$, that is the precisely the value obtained from equation \eqref{eq:nonsimpleeq2} substituting $\gamma=0$ and $e=e^*$. This is also the value above which the catenaries do not exist, corresponding to the maximum of the blue curve in Figure 5.3 of \cite{bevilacqua2026existence}. For $\lambda< \sfrac{1}{m}$ and $\lambda>\sfrac{1}{m}$ we obtain the characterization of the extremals just described.

\begin{figure}[h]
    \centering
    \includegraphics[width=0.5\linewidth]{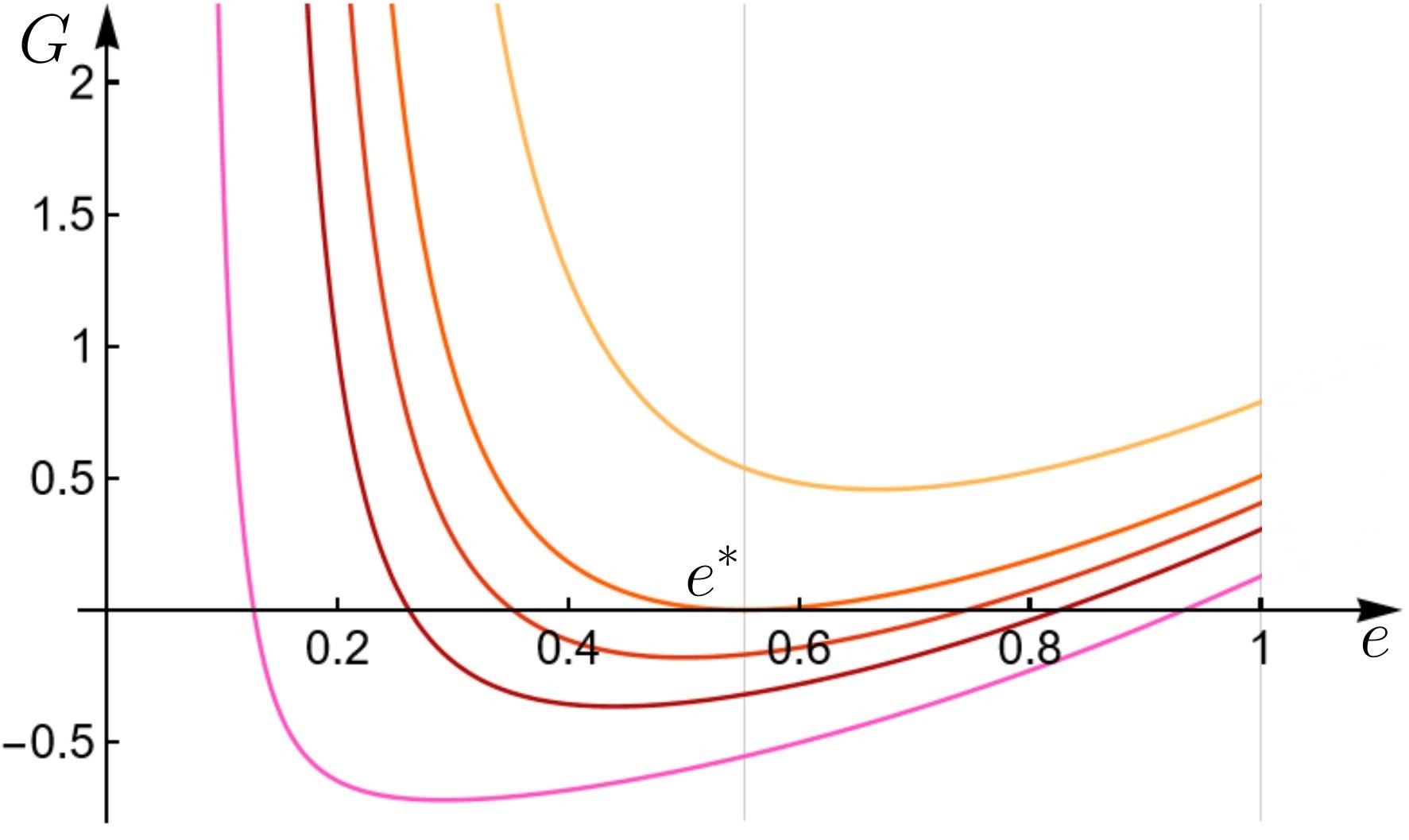}
    \caption{Plot of the function $G$ for $\gamma=0$, for the following values of $\lambda$: from the bottom to the top, $\lambda=0.35, \omega, 0.6,\sfrac{1}{m},0.8$. For $\lambda<\sfrac{1}{m}$ we have two simple zeros $e_1^*$ and $e_2^*$, the lower one corresponding to an unstable extremal since $G'(e_1^*)>0$ and the greater one corresponding to a local minimizer since $G'(e_2^*)>0$. For $\lambda=\sfrac{1}{m}$, we have a non-simple zero $e^*$. For $\lambda>\sfrac{1}{m}$, the function $G$ does not have zeros.}
    \label{fig:casoc0}
\end{figure}

\section*{Acknowledgments}
CL and AM acknowledge Gruppo Nazionale per la Fisica Matematica (GNFM) of Istituto Nazionale di Alta Matematica (INdAM).

\section*{Funding}
\begin{itemize}
\item GB and LL are supported by Gruppo Nazionale per l'Analisi Matematica, la Probabilit\`a e le loro Applicazioni (GNAMPA) of Istituto Nazionale di Alta Matematica (INdAM) through the INdAM-GNAMPA project 2026 CUP E53C25002010001.
\end{itemize}

\section*{Conflict of interest and data availability statements}
The authors declare that they have no known competing financial interests or personal relationships that could have appeared to influence the work reported in this paper. Moreover,  no additional data are included.


\printbibliography
\end{document}